%% file: main.tex
\documentclass[final,onefignum,onetabnum]{siamart251216}

\input{ex_shared}

\usetikzlibrary{calc}
\usepackage{float}
\usepackage{array}
\providecolor{cE}{HTML}{0072B2}
\providecolor{cN}{HTML}{D55E00}
\providecolor{cS}{HTML}{009E73}
\providecolor{cC}{HTML}{CC79A7}

\ifpdf
\hypersetup{
  pdftitle={TenParse: Learning-Guided Structure Search for Tree Tensor Networks},
  pdfauthor={Zakaria Baba, Houman Owhadi},
  colorlinks=false,
  pdfborder={0 0 1},
  linkbordercolor={1 0.85 0},
  citebordercolor={0 0.6 0},
  urlbordercolor={0 0.5 1}
}
\fi

\newcommand{\crefnp}{\cref}
\newcommand{\Crefnp}{\Cref}
\crefname{section}{Section}{Sections}
\crefname{subsection}{Subsection}{Subsections}
\crefname{subsubsection}{Subsection}{Subsections}
\Crefname{subsubsection}{Subsection}{Subsections}
\crefname{appendix}{Appendix}{Appendices}
\Crefname{appendix}{Appendix}{Appendices}
\makeatletter
\g@addto@macro\appendix{\crefalias{section}{appendix}%
  \crefalias{subsection}{appendix}\crefalias{subsubsection}{appendix}}
\makeatother

\begin{document}

\maketitle

\begin{abstract}
Tensor-network compression depends critically on the network topology. We
introduce \textsc{TenParse}, a learning-guided method for selecting tree
tensor networks at a prescribed relative approximation error. \textsc{TenParse} searches over topologies by inserting one cut at a time, and scores each topology by the smallest storage that satisfies an upper bound on the error, computed from the singular values of its cuts. We show that this search is hard in the worst case: a near-optimal topology requires the spectra of exponentially many cuts, and remains NP-hard to find, in the order of the tensor, even when all spectra are known. In practice, tensors have structure,
which \textsc{TenParse} learns to exploit. A policy--value network guides
Monte Carlo tree search and conditions its decisions on the cut spectra
acquired during numerical evaluations. These computations therefore both
assess candidate topologies and provide information that guides subsequent
exploration. A single network, trained on synthetic tensors only, handles varying
tensor orders and mode sizes of real and synthetic data. We also bound the loss due to the surrogate,
and derive spectral certificates that compare a network with the best one
over all tree topologies. On small tensors, \textsc{TenParse} is
near-optimal, at a fraction of the cost of exhaustive search. On larger
tensors, it is competitive with the state of the art, improving compression
in 74\% of 117 scientific instances, with compression ratios up to $34.8$
times higher.
\end{abstract}


\section{Introduction}\label{sec:intro}

Many problems in scientific computing are posed in tensor product spaces.
Their unknown $u$ depends on $d$ variables and belongs to a tensor product
of separable Hilbert spaces,
\[
  u\in\mathcal V=V_1\otimes\cdots\otimes V_d.
\]

The element $u$ may
be, for instance, the solution of a parametric or stochastic partial
differential
equation~\cite{khoromskij_tensor-structured_2011,kressner_low-rank_2011,matthies_solving_2012,dolgov_polynomial_2015,eigel_adaptive_2017},
the value function of a high-dimensional optimal control
problem~\cite{dolgov_tensor_2021}, the probability distribution
governed by the chemical master equation~\cite{kazeev_direct_2014,dolgov_simultaneous_2013},
the wavefunction of a quantum many-body
system~\cite{white_density_1992,schollwoeck_density-matrix_2011,orus_practical_2014,szalay_tensor_2015}, a posterior density
in Bayesian inference~\cite{dolgov_approximation_2020,cui_deep_2022}, a multivariate function
available only through point
evaluations~\cite{oseledets_tt-cross_2010,gorodetsky_continuous_2018}, or
a function learned from
data~\cite{kolda_tensor_2009,sidiropoulos_tensor_2017,novikov_tensorizing_2015,stoudenmire_supervised_2017,cohen_expressive_2016}.

Any numerical treatment of $u$ requires a finite representation. A
natural one comes from an orthonormal basis $\{e^j_i\}_{i\in\mathcal I_j}$
of each $V_j$, given for instance by a grid discretization, orthogonal
polynomials, trigonometric functions, or wavelets. The products
$e^1_{i_1}\otimes\cdots\otimes e^d_{i_d}$ form an orthonormal basis of
$\mathcal V$, so $u$ is entirely determined by its coefficients.
Retaining $n_j$ basis functions in the $j$th variable and collecting the
corresponding coefficients in an order-$d$ tensor
$\mathcal X\in\mathbb R^{n_1\times\cdots\times n_d}$ gives
\[
  u\approx\sum_{i_1=1}^{n_1}\cdots\sum_{i_d=1}^{n_d}
  \mathcal X_{i_1,\dots,i_d}\,e^1_{i_1}\otimes\cdots\otimes e^d_{i_d}.
\]

Thus, storing $u$ requires storing the $n_1\cdots n_d$ entries of
$\mathcal X$, a number exponential in $d$. One must therefore approximate
$u$ with far fewer parameters. Dimension reduction and low-rank methods do so
by approximating $u$ in a low-dimensional subspace of $\mathcal V$ adapted
to it~\cite{benner_survey_2015,quarteroni_reduced_2016,bachmayr_tensor_2016}. Among them, tensor
networks~\cite{bachmayr_tensor_2016} have become a central tool in many scientific computing
applications~\cite{cirac_matrix_2021,chan_density_2011,wang_multilayer_2003,bachmayr_low-rank_2023,nouy_chapter_2017,
kormann_semi-lagrangian_2015,gourianov_quantum-inspired_2022,dolgov_approximation_2020,nunez_fernandez_learning_2022,gray_hyper-optimized_2021,cichocki_tensor_2016},
but their efficiency depends on choosing a network adapted to the data at
hand. In this paper, we exploit features of the dense tensor to identify the
tensor network structure that best reflects the interactions between the
variables of the model. This problem is known in the literature as tensor
network structure search (TNSS).

\input{figures/snapshots}

\subsection{Building a tensor network step by step: an informal overview}
\label{sec:overview}
 
In many applications, tensor data are handled as matrices.
For example, in proper orthogonal decomposition (POD)~\cite{sirovich_turbulence_1987},
$\mathcal X$ samples a space--time field, with $i_1,\dots,i_{d-1}$ indexing
space and $i_d$ time, and each snapshot, the field at a fixed time, becomes a
column of the matrix
\[
  M\in\mathbb R^{m\times n_d},
  \qquad
  M_{(i_1,\dots,i_{d-1}),\,i_d}=\mathcal X_{i_1,\dots,i_d},
\]
with $m=n_1\cdots n_{d-1}$ (\Cref{fig:snapshots}). One then
seeks a low-rank factorization
\[
  M\approx UV^{\top},
  \qquad
  U\in\mathbb R^{m\times r},\quad V\in\mathbb R^{n_d\times r},
  \quad r\ll\min(m,n_d).
\]
The truncated singular value decomposition gives the best such
approximation, with Frobenius error
$\bigl(\sum_{k>r}\sigma_k^2\bigr)^{1/2}$, where the $\sigma_k$ are the
singular values of $M$~\cite{eckart_approximation_1936}. This is the idea behind
principal component analysis (PCA)~\cite{jolliffe_principal_2002}. The columns of $U$
are spatial modes, the columns of $V$ their evolution in time, and $M$ is
stored with $r(m+n_d)$ parameters instead of $m\,n_d$.

From a tensor perspective, POD slices $\mathcal X$
along one direction, time, and seeks low-rank structure in the resulting
matricization. It is only one of many: each grouping of the variables,
called a \emph{cut}, defines another matricization
(\Cref{def:matricization}), with its own low-rank structure. We represent
them in graphs called tensor networks (\Crefnp{fig:snapshots}(g)
and~\Crefnp{sec:ttn}), where a tensor is a vertex with one leg per variable and a
cut splits a vertex in two.

\input{figures/cuts}

Cuts can be combined. \Cref{fig:cuts} applies four of them to an
order-$4$ tensor. The first, $\{1,2\}$, splits $\mathcal X$ into two
vertices joined by a bond, as in POD. Each vertex is again
a tensor and can be cut in turn: every further cut splits one vertex and
adds one bond, that is, one summation index in the decomposition. Three
cuts give a chain, the tensor train (TT)~\cite{oseledets_tensor-train_2011}. A cut can
be added only if its group of variables is nested in or disjoint from
each group already cut. Families of cuts with this property are called
\emph{laminar} (\Cref{def:laminar}), and they span all tree tensor
networks (TTN) up to redundant cores (\Cref{lem:laminar}).
 
When the bonds stay small, such a network needs far fewer entries than
$\mathcal X$: for the tensor train of \Cref{fig:cuts}(d), the number of
entries grows linearly with the order instead of exponentially. A bond is
small only if the tensor has low rank across its cut. Each topology thus
exposes a different low-rank structure, and the same tensor can be compressed
well by one topology and poorly by another.

Choosing the cuts is the purpose of this paper: given a tensor and a
tolerance on the relative error, we seek the tree tensor network of smallest
storage. This problem is NP-hard (\cref{app:nphard}). We formulate it as a
sequential decision problem, in which each decision inserts one
cut (\Cref{sec:mdp}), and solve it by a Monte Carlo tree search guided by a
policy--value network trained by reinforcement learning
(\Cref{sec:network}).

\paragraph{Contributions}
\begin{itemize}
\item We show that structure search is hard in the worst case. A near-optimal
topology requires the spectra of exponentially many cuts
(Theorem~\ref{thm:query-lb}), and finding it remains NP-hard in the order of the
tensor even when all spectra are known (Theorem~\ref{thm:known-spectra}).
\item We derive a lower bound on the optimal storage over all tree topologies,
computed from the spectra of a subset of cuts (Theorem~\ref{thm:certificate}). It
certifies a network regardless of how it was computed, and bounds the loss due
to the spectral surrogate (Subsection~\ref{subsec:certificates}).
\item We introduce \textsc{TenParse}, a Monte Carlo tree search guided by a
policy--value network that conditions on the cut spectra acquired during the
search (Section~\ref{sec:method}). A single network, trained on synthetic
tensors only, handles varying orders and mode sizes.
\item On small tensors, \textsc{TenParse} is near-optimal at a fraction of the
cost of exhaustive search. On 117 scientific tensors, it improves compression
over HiST in 74\% of the instances, with compression ratios up to 34.8 times
higher (Section~\ref{sec:results}).
\end{itemize}
Section~\ref{sec:prelim} sets up the problem, Section~\ref{sec:theory} gives the
theory, Section~\ref{sec:method} describes \textsc{TenParse},
Section~\ref{sec:setup} the experimental setup, Section~\ref{sec:results} the
results, and Section~\ref{sec:conclusion} concludes.

\subsection{Related work}\label{subsec:related-work}
Structure search has a substantial literature. For trees, the dimension tree
of the hierarchical format can be improved by local
changes~\cite{ballani_tree_2014} or built greedily~\cite{jermyn_efficient_2019}, and trees are
adapted when learning functions from samples~\cite{grelier_learning_2019,grelier_learning_2022,haberstich_active_2021,michel_learning_2022}.
In quantum chemistry and many-body physics, the tree follows the entanglement
of the system: variable orbital placement~\cite{murg_tree_2015}, local reconnections
driven by entanglement entropy or mutual
information~\cite{hikihara_automatic_2023,hikihara_improving_2025,watanabe_ttnopt_2026,harada_tensor_2025,akamatsu_plastic_2026},
spectral clustering of the variables~\cite{sims-goh_multivariate_2026}. Ordering the
variables of a tensor train is the special case where the topology is a
chain~\cite{dupuy_inversion_2020,acharya_qubit_2022,chen_one-dimensional_2024}.

Beyond trees, topologies are searched over general graphs: by
enumeration~\cite{hayashi_einconv_2019}, evolutionary algorithms~\cite{li_evolutionary_2020}, greedy
growth~\cite{hashemizadeh_adaptive_2021}, correlation-driven
connectivity~\cite{nie_adaptive_2021,nie_adaptive_2023,liu_adaptively_2023}, local sampling and alternating
enumeration~\cite{li_permutation_2022,li_alternating_2023}, sparsity-inducing
regularization~\cite{zheng_svdinstn_2024}, or renormalization-group
heuristics~\cite{wang_renormalization_2026}. Scoring a candidate requires fitting it to the
tensor, which confines these searches to few candidates and small orders. 

Closest to this paper,
CADET~\cite{guo_tensor_2026} scores every candidate tree from the singular values of
its cuts and selects the best by enumeration;
HiST~\cite{guo_hierarchical_2026} builds the tree top down, by entropy-guided clustering and
index reshaping, and is the state of the art for large orders. They are the
two references of \cref{sec:eval-protocol}.

Recent methods also use learning: a Bayesian
posterior~\cite{zeng_bayesian_2024} or a mixture of experts~\cite{zhou_tensor_2026} is
fitted to each tensor, and large language models propose
structures~\cite{iacovides_domain-aware_2025} or whole search
heuristics~\cite{zeng_tngps_2024}. Reinforcement learning has been used to search low-rank
decompositions of the matrix multiplication tensor, with
AlphaZero~\cite{fawzi_discovering_2022}. In each case, the learned part is refitted for
every tensor, or produced once and applied unchanged to all of them. \textsc{TenParse}
learns the search itself, which brings three properties. It needs no prior on
the physics: the network is trained on synthetic tensors only, starts from the
dense tensor, and everything it knows about the instance comes from a sketch
computed once and from the singular values acquired during the search. It does
not prune: the network only decides which topologies to try first. And it
adapts: the network is trained by self-play, so the same loop fine-tunes it to
a specific domain, order range, or tolerance.

\section{Preliminaries}\label{sec:prelim}

This section makes precise the objects introduced informally
in~\Cref{sec:overview}; \Cref{fig:summary_of_notations} summarizes the notation on an
example. We restrict to tensor networks whose topology is a tree.
\subsection{Tree tensor networks}\label{sec:ttn}
 
Let $\mathcal{X}\in\mathbb{R}^{n_1\times\cdots\times n_d}$ be a \emph{nonzero} order-$d$
tensor with entries $\mathcal{X}_{i_1,\dots,i_d}$, where $i_k\in[n_k]:=\{1,\dots,n_k\}$. We call the elements of $[d]$ the physical modes and
set $n:=\max_{k} n_k$ and $D:=\prod_{k=1}^{d} n_k$, the storage of the
dense representation.

\begin{definition}[Tree topology]\label{def:topology}
A \emph{tree topology} on $[d]$ is a tree $G=(V,E)$ together with an
assignment of each physical mode to a vertex, such that every leaf receives
at least one mode. We write $P(v)\subseteq[d]$ for the physical modes
assigned to $v\in V$, and $\delta(v)\subseteq E$ for the edges incident
to $v$.
\end{definition}

\begin{definition}[Tree tensor network]\label{def:ttn}
Let $G=(V,E)$ be a tree topology on $[d]$ and let
$\mathbf{r}=(r_e)_{e\in E}\in\mathbb{N}^{E}$. A \emph{tree tensor network}
(TTN) with topology $G$ and bond dimensions $\mathbf{r}$ is a collection of
tensors called \emph{cores} $\{\mathcal{G}^{(v)}\}_{v\in V}$, where $\mathcal{G}^{(v)}$ has
one index $i_k\in[n_k]$ for each $k\in P(v)$ and one index
$\alpha_e\in[r_e]$ for each $e\in\delta(v)$; each edge $e$ is the
\emph{bond} between the two cores it joins, and $r_e$ is its \emph{bond
dimension}. It represents the tensor
\begin{equation}\label{eq:ttn}
  \widehat{\mathcal{X}}_{i_1,\dots,i_d}
  =\sum_{(\alpha_e)_{e\in E}}\ \prod_{v\in V}
  \mathcal{G}^{(v)}\bigl[(i_k)_{k\in P(v)},\,(\alpha_e)_{e\in\delta(v)}\bigr].
\end{equation}
We write $\mathrm{TN}(G,\mathbf{r})$ for the set of all tensors of this
form.
\end{definition}
 
In~\eqref{eq:ttn}, each physical index appears in exactly one core and
each bond index in the two cores at the ends of its edge. For the tensor
train of~\Cref{fig:topologies}(b), for instance, \eqref{eq:ttn} reads
\[
  \widehat{\mathcal{X}}_{i_1,i_2,i_3,i_4}
  =\sum_{\alpha_1,\alpha_2,\alpha_3}
  \mathcal{G}^{(1)}_{i_1,\alpha_1}\,
  \mathcal{G}^{(2)}_{\alpha_1,i_2,\alpha_2}\,
  \mathcal{G}^{(3)}_{\alpha_2,i_3,\alpha_3}\,
  \mathcal{G}^{(4)}_{\alpha_3,i_4}.
\]
 
The storage of a TTN is its number of core entries,
\begin{equation}\label{eq:stor}
  \mathrm{stor}(G,\mathbf{r})
  =\sum_{v\in V}\Bigl(\prod_{k\in P(v)} n_k\Bigr)
               \Bigl(\prod_{e\in\delta(v)} r_e\Bigr).
\end{equation}
For the tensor train above, with bond dimensions $r_1,r_2,r_3$, this gives
$n_1r_1+n_2r_1r_2+n_3r_2r_3+n_4r_3$; with all bond dimensions at most $r$,
the storage of a tensor train is at most $2nr+(d-2)nr^2$, linear in $d$
rather than exponential.
 
\Cref{fig:topologies} shows well-known topologies for $d=4$. The dense
representation is a single vertex carrying all modes. The tensor
train~\cite{oseledets_tensor-train_2011} is a chain with one mode per core. The
hierarchical Tucker format~\cite{hackbusch_new_2009,grasedyck_hierarchical_2010} is a
binary tree whose leaves carry one mode each. The Tucker
format~\cite{tucker_mathematical_1966,de_lathauwer_multilinear_2000} is a star, with a central core
linked to one factor per mode. No topology is universally efficient for compression: the best one depends on
the tensor at hand.

Each edge $e$ of $G$ induces a cut: removing $e$ splits the physical modes
into two sets, $A_e$ and its complement $A_e^c$.

\input{fig_topologies}

\subsection{Tensor network structure search}\label{sec:tnss}

Given $\varepsilon\in(0,1)$, tensor network structure search (TNSS) seeks the tree tensor network
of smallest storage that approximates $\mathcal{X}$ to relative accuracy
$\varepsilon$:
\begin{equation}\label{eq:tnss}
  \min_{G,\,\mathbf{r}}\ \mathrm{stor}(G,\mathbf{r})
  \quad\text{s.t.}\quad
  \mathrm{err}_{\mathcal{X}}(G,\mathbf{r})
  :=\min_{\mathcal{Y}\in\mathrm{TN}(G,\mathbf{r})}
  \frac{\|\mathcal{X}-\mathcal{Y}\|_F}{\|\mathcal{X}\|_F}\le\varepsilon.
  \tag{TNSS}
\end{equation}

Evaluating $\mathrm{err}_{\mathcal{X}}$ is NP-hard in general: for $d=3$, a
chain, and unit ranks, it is the best rank-one approximation
problem~\cite[Thm.~1.13]{hillar_most_2013}. Structure search itself is
commonly stated to be NP-hard~\cite{zheng_svdinstn_2024,iacovides_domain-aware_2025},
or conjectured to be~\cite{li_evolutionary_2020}, but we could not find a
proof in the literature. We exploit the hardness of rank-one approximation to
give one (\cref{prop:nphard} in \cref{app:nphard}). This proof does not
isolate the difficulty of choosing the topology, which plays no role in it;
\cref{subsec:query-lb} addresses this question. Because
$\mathrm{err}_{\mathcal X}$ is hard to evaluate, it is replaced in practice by
bounds based on matricizations~\cite{guo_tensor_2026,guo_hierarchical_2026},
which we now recall.

\begin{definition}[Matricization and spectral tail]\label{def:matricization}
For a nonempty strict subset $A\subset[d]$, let
$n_A:=\prod_{k\in A}n_k$. The \emph{$A$-matricization}
$\mathcal{X}^{\langle A\rangle}\in\mathbb{R}^{n_A\times n_{A^c}}$ is the
matrix whose rows are indexed by $(i_k)_{k\in A}$ and whose columns are
indexed by $(i_k)_{k\notin A}$. With
$\sigma_{A,1}\ge\sigma_{A,2}\ge\cdots$ its singular values, the
\emph{spectral tail} of rank $r$ is
\begin{equation}\label{eq:tail}
  \tau_A(r):=\Bigl(\sum_{j>r}\sigma_{A,j}^2\Bigr)^{1/2}.
\end{equation}
\end{definition}
 
By the Eckart--Young theorem, $\tau_A(r)$ is the error of the best
rank-$r$ approximation of $\mathcal{X}^{\langle A\rangle}$; since
$\mathcal{X}^{\langle A^c\rangle}$ is its transpose, both sides of a cut
have the same tails.

The hierarchical SVD (HSVD)~\cite{grasedyck_hierarchical_2010} builds a
network from these spectra; it extends the TT-SVD~\cite{oseledets_tensor-train_2011} and
the HOSVD~\cite{de_lathauwer_multilinear_2000} from chains and stars to general trees. Fix a
root vertex and take $A_e$ on the side of $e$ away from it. For each edge
$e$, HSVD computes the $r_e$ leading left singular vectors of
$\mathcal{X}^{\langle A_e\rangle}$ and projects $\mathcal{X}$ onto their
span; the result, $\mathrm{HSVD}_{G,\mathbf{r}}(\mathcal{X})$, lies in
$\mathrm{TN}(G,\mathbf{r})$. The construction and its error bound are stated
in~\cite{grasedyck_hierarchical_2010} for binary trees and
in~\cite[Thm.~11.58]{hackbusch_tensor_2012} and~\cite[Sect.~3.4.2]{nouy_chapter_2017} for
general dimension trees.

The next result shows that the cut spectra bound the error from both
sides.
 
\begin{proposition}[Spectral bounds]\label{prop:bounds}
Let $G=(V,E)$ be a tree topology on $[d]$ and $\mathbf{r}\in\mathbb{N}^{E}$
bond dimensions. Then
\begin{equation}\label{eq:bounds}
  \max_{e\in E}\ \tau_{A_e}(r_e)
  \ \le\ \mathrm{err}_{\mathcal{X}}(G,\mathbf{r})\,\|\mathcal{X}\|_F
  \ \le\ \Bigl(\sum_{e\in E}\tau_{A_e}(r_e)^2\Bigr)^{1/2}.
\end{equation}
\end{proposition}

\begin{proof}
Let $\mathcal{Y}\in\mathrm{TN}(G,\mathbf{r})$ and $e\in E$. Contracting
the cores on each side of $e$ writes $\mathcal{Y}^{\langle A_e\rangle}$ as
a product of two matrices with inner dimension $r_e$, so
$\operatorname{rank}(\mathcal{Y}^{\langle A_e\rangle})\le r_e$, and
Eckart--Young gives $\|\mathcal{X}-\mathcal{Y}\|_F\ge\tau_{A_e}(r_e)$.
This holds for every $\mathcal{Y}$, hence the lower bound. For the upper
bound, we refer to~\cite[Thm.~11.58]{hackbusch_tensor_2012}.

\end{proof}
 
\paragraph{Spectra formulation}
Following~\cite{guo_tensor_2026}, replacing $\mathrm{err}_{\mathcal{X}}$ by the upper bound in~\eqref{eq:bounds} defines the
\emph{spectral score} of a topology $G$,
\begin{equation}\label{eq:certificate}
  S_\varepsilon(G):=\min_{\mathbf{r}\in\mathbb{N}^{E}}\
  \mathrm{stor}(G,\mathbf{r})
  \quad\text{subject to}\quad
  \sum_{e\in E}\tau_{A_e}(r_e)^2\le\varepsilon^2\|\mathcal{X}\|_F^2,
\end{equation}
and the spectral problem
\begin{equation}\label{eq:approx-tnss}
  \min_{G}\ S_\varepsilon(G).
  \tag{S-TNSS}
\end{equation}

By \Cref{prop:bounds}, every pair $(G,\mathbf{r})$ that satisfies the
constraint in~\eqref{eq:certificate} has
$\mathrm{err}_{\mathcal{X}}(G,\mathbf{r})\le\varepsilon$,
so~\eqref{eq:approx-tnss} is a restriction of~\eqref{eq:tnss}. The loss is
bounded: if $\mathrm{err}_{\mathcal{X}}(G,\mathbf{r})\le\varepsilon$, the
lower bound gives $\tau_{A_e}(r_e)\le\varepsilon\|\mathcal{X}\|_F$ for each
of the $|E|$ edges, so the constraint holds with $\varepsilon$ replaced by
$\varepsilon\sqrt{|E|}$. \eqref{eq:approx-tnss} is the problem solved in
this paper. See \Cref{subsec:certificates} for a more detailed discussion of this choice and its limitations.

\input{fig_summary_of_notations}

\subsection{The combinatorics of TNSS}\label{sec:laminar}

A direct solution of~\eqref{eq:approx-tnss} uses the spectra of all cuts.
Acquiring them up front, as in~\cite{guo_tensor_2026}, is expensive in general,
and even with all spectra at hand, ranking the topologies requires
solving~\eqref{eq:certificate} for super-exponentially many of them. \Cref{sec:overview} built a network by inserting one cut at a time
(\Cref{fig:cuts}); to formalize this construction as a sequential decision
problem (\Cref{sec:mdp}), we use an equivalent description of the
topologies by the sets of cuts they induce (\cref{lem:laminar}).

A cut splits the modes into two nonempty sets, $A$ and $A^c$, and is thus
given by a subset of $[d]$, as in \Cref{sec:overview}. Since $A$ and $A^c$
give the same cut, we represent the cut $A\mid A^c$ by its smaller side,
with the side containing mode~$1$ in case of a tie, and write
$\mathcal{C}_d$ for the $2^{d-1}-1$ resulting subsets of $[d]$. A tree topology is then represented
by its cuts, one set per edge. For the tensor train of
\Crefnp{fig:topologies}(b), these sets are $\{1\}$, $\{1,2\}$, and $\{4\}$.
They are pairwise nested or disjoint, as the vertices of a dimension
tree~\cite{hackbusch_new_2009,grasedyck_hierarchical_2010}.
 
\begin{definition}[Laminar family]\label{def:laminar}
A family $\mathcal{F}\subseteq\mathcal{C}_d$ is \emph{laminar} if any two
of its sets are nested or disjoint. Its tree $G_{\mathcal{F}}$ is the
inclusion tree of $\mathcal{F}\cup\{[d]\}$, in which each mode is
assigned to the smallest set that contains it (\Cref{fig:summary_of_notations}).
\end{definition}

 As in a dimension
tree~\cite{hackbusch_new_2009,grasedyck_hierarchical_2010}, the sets can
also be carried by the vertices. For this, we root $G_{\mathcal{F}}$ at
$[d]$. Each vertex $v$ is then the set of the modes carried by its subtree,
and the edge between $v$ and its parent induces the cut $v$
(\Cref{fig:summary_of_notations}). The \emph{children} $C(v)$ of $v$ are
the maximal sets of $\mathcal{F}$ strictly contained in $v$, and $v$ is
their \emph{parent}.

Not every tree topology is of the form $G_{\mathcal{F}}$: a vertex without
modes and with two neighbors gives its two edges the same cut, which no
laminar family can encode twice.

\begin{definition}[Admissible topology]\label{def:admissible}
A tree topology is \emph{admissible} if every vertex with at most two
neighbors carries at least one mode. We write $\mathcal{T}_d$ for the set
of admissible tree topologies on $[d]$.
\end{definition}

For instance, the dimension tree of the hierarchical Tucker format is not
admissible (\Cref{fig:ht6}).

\input{fig_ht6}

\begin{lemma}[Laminar encoding]\label{lem:laminar}\label{lem:admissible}
\textup{(i)} The map $\mathcal{F}\mapsto G_{\mathcal{F}}$ is a bijection
from the set $\mathcal{L}_d$ of laminar families in $\mathcal{C}_d$ onto
$\mathcal{T}_d$.
\textup{(ii)} Restricting~\eqref{eq:tnss} and~\eqref{eq:approx-tnss} to
$\mathcal{T}_d$ does not change their optimal values.
\end{lemma}

The proof is given in~\Cref{app:laminar}.
 
Structure search thus amounts to inserting cuts, starting from the dense
tensor. A cut $A\in\mathcal{C}_d\setminus\mathcal{F}$ is
\emph{compatible} with $\mathcal{F}$ if $\mathcal{F}\cup\{A\}$ is
laminar, and inserting it splits one core of $G_{\mathcal{F}}$ into two.
Finally, a \emph{cut budget} $K$ bounds
$|\mathcal{F}|$; we write $\mathcal{L}_d^K\subseteq\mathcal{L}_d$ for the
laminar families with at most $K$ cuts. Bond dimensions are indexed by cuts: we write $e_A$ for the edge that
induces $A$ and $r_A$ for its bond dimension (\Cref{fig:summary_of_notations}).

\begin{remark}[Enumeration]\label{rem:count}
For $d\ge3$, $|\mathcal{L}_d|=2^d s_d$, where $s_d$ is the number of trees
with $d$ labeled leaves and no vertex of degree two~\cite{oeis_foundation_inc_a000311_2026}:
each admissible topology arises from exactly one such tree by choosing,
for every leaf, whether to keep it or to merge it into its neighbor. In
particular, $|\mathcal{L}_d|\ge 2^d(2d-5)!!$ \cite{semple_phylogenetics_2003}, which grows super-exponentially.
\end{remark}

\section{Theoretical foundations of the search}\label{sec:theory}

This section establishes two results about (TNSS). First, we introduce a
lower bound on the optimal storage over all tree topologies
(\Cref{subsec:certificates}). It uses only the spectra of a subset of cuts,
and certifies a network regardless of how it was computed. Second, we show that
choosing the topology is hard, both in the number of spectra it requires and
in computation (\Cref{subsec:query-lb}). Since these bounds hold for every
search, efficiency can only come from the structure of the tensors that arise
in applications. This motivates a data-driven
approach~\cite{gupta_pac_2017,balcan_data-driven_2021}: \textsc{TenParse}
(\Cref{sec:method}) learns its search strategy from data, and self-play can
refine it on new classes of tensors.
 
\subsection{S-TNSS versus TNSS}\label{subsec:certificates}

Structure search methods share a limitation: their output cannot be
certified. They either explore only some topologies heuristically, or score each topology by a
proxy. The lower bound of this subsection addresses this limitation. To our
knowledge, it is the first that can certify optimality from spectral information alone. We show that it is
asymptotically tight for tensors with geometrically decaying spectra. We then
use it to bound the gap between (S-TNSS) and (TNSS), and to assess the
topologies returned by \textsc{TenParse}.

A network $(G,\mathbf r)$ is within $\varepsilon$ of $\mathcal X$ if
$\mathrm{err}_{\mathcal X}(G,\mathbf r)\le\varepsilon$, and we write
$C_\varepsilon(G)$ for the smallest storage of such a network on $G$. The
optimal values of (TNSS) and (S-TNSS) are
$C_\varepsilon^\star:=\min_G C_\varepsilon(G)$ and
$S_\varepsilon^\star:=\min_G S_\varepsilon(G)$, with $S_\varepsilon(G)$
as in~\eqref{eq:certificate}.

To construct this lower bound, we relax the spectral constraint of
(S-TNSS). Let $r_A(\varepsilon)$ be the smallest rank $r$ with
$\tau_A(r)\le\varepsilon\|\mathcal X\|_F$. As in the proof of
\cref{prop:bounds}, the Eckart--Young theorem shows that every network
within $\varepsilon$ of $\mathcal X$ has rank at least $r_A(\varepsilon)$
across every cut $A$, including the cuts that are not edges of its
topology. We propose to impose only this necessary condition, across every
cut. For a network, the rank across a cut is at most the product of the
dimensions of any set of legs that separates the cut.

The \emph{legs} of a network are its bonds, of dimension $r_e$, and its
physical indices, of dimension $n_k$. For a set $S$ of legs, let $N_S$ be
the product of their dimensions. The set $S$ \emph{separates} a cut $A$ if
removing its legs disconnects the modes of $A$ from the other modes, and
$\Gamma_G(A;\mathbf r)$ is the smallest $N_S$ over the sets $S$ that
separate $A$.  For the tensor train of
\Crefnp{fig:capacity}(a) and the cut $\{1,3\}$, the bond $\alpha_1$ and the
physical index $i_3$ separate it, with $N_S=r_1n_3$.

\input{fig_capacity}

\begin{lemma}[Capacity~\cite{cui_quantum_2016}]\label{lem:capacity}
Every $\mathcal Y\in\mathrm{TN}(G,\mathbf r)$ satisfies
$\operatorname{rank}\mathcal Y^{\langle A\rangle}\le\Gamma_G(A;\mathbf r)$
for every cut $A$.
\end{lemma}

\begin{proof}
Let $S$ be a set of legs that separates $A$ from $A^c$, and let $N_S$ be the
product of their dimensions. Fix a value $\sigma$ of the tuple of indices of
$S$, and let $T_\sigma$ be the corresponding term of
$\mathcal Y^{\langle A\rangle}$: the sum over the other bond indices,
restricted to the entries whose physical indices in $S$ take the values
given by $\sigma$. Once the legs of $S$ are removed, every remaining bond
joins two cores of the same connected part of the network, and no part
carries modes of both $A$ and $A^c$. The sum over the remaining bonds thus
factorizes over the parts, and
\[
T_\sigma[i_A,i_{A^c}]=g_\sigma(i_A)\,h_\sigma(i_{A^c}),
\]
where $g_\sigma$ is the product of the parts that carry modes of $A$, and
$h_\sigma$ the product of the other parts; the constraints on the physical
indices of $S$ split between the two sides in the same way. In
\Cref{fig:capacity}(a), for instance, $\sigma=(a,c)$ fixes $\alpha_1=a$ and
$i_3=c$, and
\[
T_\sigma[(i_1,i_3),(i_2,i_4)]
=\underbrace{\mathbf 1[i_3=c]\,\mathcal G^{(1)}_{i_1,a}}_{g_\sigma(i_1,i_3)}\
\underbrace{\sum_{\alpha_2,\alpha_3}\mathcal G^{(2)}_{a,i_2,\alpha_2}\,
\mathcal G^{(3)}_{\alpha_2,c,\alpha_3}\,\mathcal G^{(4)}_{\alpha_3,i_4}}_{h_\sigma(i_2,i_4)} .
\]
Hence
$\operatorname{rank}T_\sigma\le1$. The matricization is nothing but the sum
of these $N_S$ terms, $\mathcal Y^{\langle A\rangle}=\sum_\sigma T_\sigma$,
so $\operatorname{rank}\mathcal Y^{\langle A\rangle}\le N_S$. Taking the
smallest $N_S$ over the sets $S$ that separate $A$ gives the claim.
\end{proof}

For a set $\mathcal Q\subseteq\mathcal C_d$ of cuts, let
\[
L_\varepsilon(\mathcal Q):=\min\bigl\{\mathrm{stor}(G,\mathbf r):\
G\in\mathcal T_d,\ \Gamma_G(A;\mathbf r)\ge r_A(\varepsilon)\ \text{for every }
A\in\mathcal Q\bigr\},
\]
and $L_\varepsilon^{\rm all}:=L_\varepsilon(\mathcal C_d)$. The dense
topology satisfies all the constraints, so these minima exist.

\begin{theorem}\label{thm:certificate}
If $\mathcal Q\subseteq\mathcal Q'$, then
$L_\varepsilon(\mathcal Q)\le L_\varepsilon(\mathcal Q')\le
L_\varepsilon^{\rm all}\le C_\varepsilon^\star\le S_\varepsilon^\star$. A
network of storage $M$ within $\varepsilon$ of $\mathcal X$ is therefore
within a factor $M/L_\varepsilon(\mathcal Q)$ of the optimum.
\end{theorem}

\begin{proof}
Let $\mathcal Q\subseteq\mathcal C_d$, and let
$\mathcal Y\in\mathrm{TN}(G,\mathbf r)$, with $G\in\mathcal T_d$, be any
network within $\varepsilon$ of $\mathcal X$. For every cut $A\in\mathcal Q$,
Eckart--Young bounds the rank of $\mathcal Y^{\langle A\rangle}$ from below,
and \cref{lem:capacity} bounds it from above:
\[
r_A(\varepsilon)\le\operatorname{rank}\mathcal Y^{\langle A\rangle}
\le\Gamma_G(A;\mathbf r).
\]
Hence $(G,\mathbf r)$ satisfies the constraints of $L_\varepsilon(\mathcal Q)$,
and $L_\varepsilon(\mathcal Q)\le\mathrm{stor}(G,\mathbf r)$. This holds for
every network within $\varepsilon$ of $\mathcal X$ on a topology of
$\mathcal T_d$, and restricting (TNSS) to $\mathcal T_d$ does not change
$C_\varepsilon^\star$ (\cref{lem:laminar}), so
$L_\varepsilon(\mathcal Q)\le C_\varepsilon^\star$. The inequalities between
the $L_\varepsilon$ hold because adding cuts adds constraints, and
$C_\varepsilon^\star\le S_\varepsilon^\star$ is \cref{prop:bounds}.
\end{proof}

The ratio $M/L_\varepsilon(\mathcal Q)$ needs only the spectra of the cuts
in $\mathcal Q$, which can be any set of cuts. It thus certifies a network
even when only some cuts have been explored. The certificate tightens as $\mathcal Q$ grows. For a fixed topology,
relaxing the integrality of the ranks gives a convex problem in their logarithms,
and the smallest relaxed value over topologies is still a lower bound.

\begin{remark}\label{rem:gap}
A network of storage $S_\varepsilon^\star$ is within $\varepsilon$ of
$\mathcal X$ (\cref{prop:bounds}), so \cref{thm:certificate} gives
$S_\varepsilon^\star/C_\varepsilon^\star\le
S_\varepsilon^\star/L_\varepsilon^{\rm all}$. This ratio is close to one
when the spectra decay fast. Let $G_L$ be a topology that attains
$L_\varepsilon^{\rm all}$, with $b$ edges. If the ranks of its edges do not
grow when the tolerance is divided by $\sqrt b$, then
$L_\varepsilon^{\rm all}=C_\varepsilon^\star=S_\varepsilon^\star$
(\cref{cor:kappa}).
For a geometric decay, these ranks grow by about $\log b$
(\cref{lem:geometric}). Such decay is known for parametric elliptic
PDEs~\cite{bachmayr_kolmogorov_2017} and Gaussian
functions~\cite{manabe_state_2025}; for the latter,
$S_\varepsilon^\star/L_\varepsilon^{\rm all}$ tends to one as
$\varepsilon\to0$ (\cref{prop:gaussian}).
\end{remark}

\Cref{tab:certificates} reports $M/L_\varepsilon^{\rm all}$ for thirteen
scientific tensors at $\varepsilon=0.1$. All certificates are
below four, seven are below two, and the median is $1.63$. Three are equal to
one: on these instances, \textsc{TenParse} returns an optimal network among all tree
topologies. A certificate above one does not mean that the network is not
optimal, only that its optimality cannot be certified, since the lower bound
may not be attained.

\begin{table}[htbp]
\centering
\caption{Certificates $M/L^{\mathrm{all}}_\varepsilon$ at $\varepsilon=0.1$, where
$M$ is the storage of \textsc{TenParse} and $L^{\mathrm{all}}_\varepsilon$
is computed exactly by dynamic programming over the subsets of modes.}\label{tab:certificates}
\begin{tabular}{@{}lr@{\qquad\qquad}lr@{}}
\toprule
Instance & $M/L_\varepsilon^{\rm all}$ & Instance & $M/L_\varepsilon^{\rm all}$\\
\midrule
ERA5, pressure        & 1.00 & JHTDB, MHD                  & 2.12\\
Tokamak equilibrium   & 1.00 & Salinas                     & 2.56\\
ERA5, temperature     & 1.00 & SPECT, joint distribution ($d=12$) & 2.76\\
Pavia University      & 1.13 & Indian Pines                & 2.86\\
CMIP6                 & 1.51 & JHTDB, isotropic turbulence & 3.24\\
PDEBench              & 1.61 & ERA5, wind                  & 3.93\\
Gyrokinetic turbulence & 1.63 &                            & \\
\bottomrule
\end{tabular}
\end{table}

\subsection{Hardness of the search}\label{subsec:query-lb}
\Cref{app:nphard} shows that (TNSS) is NP-hard. Its proof relies on the
hardness of approximation: the hard instances have order three, the topology
is fixed, and the difficulty lies in reaching the error. We now show that the
difficulty also lies in the choice of the topology. (S-TNSS) relies only on
the spectra of the cuts: once they are known, a topology is evaluated without
further access to the tensor.
Acquiring the spectra is not cheap, but in this subsection we abstract it
into an oracle that returns the spectrum of any cut. We count the number of
calls, and place no limit on the computation between them. Any search,
deterministic or randomized, that returns a topology within a fixed factor of
the optimum, for (S-TNSS) or (TNSS), must call the oracle exponentially many
times in the order. Measured in the order, finding such a topology is still
NP-hard when all the spectra are known.

\begin{theorem}[Query lower bound]\label{thm:query-lb}
Let $d\ge8$, $0<\varepsilon\le0.1$, and $1\le\alpha\le d^2/20$. Consider the
algorithms that access a tensor $\mathcal X$ of order $d$ only through the
spectra of its matricizations $\mathcal X^{\langle A\rangle}$,
$A\in\mathcal C_d$, with any
computation in between, and that return a tree topology $\widehat G$. There
is a family of tensors of order $d$, with modes of size less than $d^2/2$,
such that, if a deterministic algorithm of this kind guarantees
\[
S_\varepsilon(\widehat G)\le\alpha\,\min_G S_\varepsilon(G)
\]
for every tensor of the family, with $S_\varepsilon$ as
in~\eqref{eq:certificate}, then it computes, for one of them, at least
$2^{d-3}/\sqrt d$ spectra. The same holds for (TNSS), with
$S_\varepsilon(G)$ replaced by
$C_\varepsilon(G)$.
\end{theorem}

There are $2^{d-1}-1$ cuts: the algorithm computes the spectra of more than
a fraction $1/(4\sqrt d)$ of them. A randomized algorithm that satisfies the
guarantee with probability at least $1/2$ on every tensor of the family
computes at least $2^{d-4}/\sqrt d$ spectra in the worst case.

\paragraph{Proof outline}
Let $d=2m$ be even; odd orders are similar, see~\cref{app:query-lb}. A cut is \emph{balanced} if it
has $m$ modes and contains mode~$1$; there are
$\nu=\frac12\binom{2m}{m}\ge2^{d-2}/\sqrt d$ of them. The goal is a family
of tensors for which no cut is helpful, except one balanced cut, hidden,
which changes from one tensor to the other. We construct one tensor
$\mathcal X_A$ for each balanced cut $A$ such that
\begin{enumerate}
\item[\textup{(i)}] across every cut $B$, all the tensors $\mathcal X_A$
with $A\ne B$ have the same spectrum;
\item[\textup{(ii)}] for $\mathcal X_A$, every topology that does not
contain $A$, that is, with no edge that induces $A$, costs more than
$\alpha$ times the optimum.
\end{enumerate}
Since a tree contains at most one balanced cut, an algorithm that returns
a topology within a factor $\alpha$ of the optimum identifies the hidden
cut. By (i), only a query of this cut reveals it, so the algorithm must
query at least $\nu-1\ge2^{d-3}/\sqrt d$ cuts. The construction of such a
family and the proof of its two properties are given in
\cref{app:query-lb}.

\Cref{thm:query-lb} counts the calls to the oracle, and places no limit on
the computation. The next result does the opposite: the spectra are known,
and we count the computation.

\begin{theorem}[Hardness with known spectra]\label{thm:known-spectra}
Let $0<\varepsilon<1$ and $\alpha\ge1$. There is a family of tensors of
order $d$, with modes of size $O(d^{3/2})$, each given by a description of
size polynomial in $d$, such that
\begin{enumerate}
\item[\textup{(i)}] for every cut $A$, the nonzero singular values of
$\mathcal X^{\langle A\rangle}$ are all equal, and their number is computed
from the description in polynomial time;
\item[\textup{(ii)}] it is NP-hard to compute, from the description of a
tensor $\mathcal X$ of the family, a tree topology $\widehat G$ such that
\[
S_\varepsilon(\widehat G)\le\alpha\,\min_G S_\varepsilon(G).
\]
\end{enumerate}
The same holds for (TNSS), with $S_\varepsilon$ replaced by $C_\varepsilon$.
\end{theorem}

\paragraph{Proof outline}
The tensors are built from graphs. Let $H$ be a graph on the modes $[d]$;
we call its edges \emph{links}, to distinguish them from the edges of a tree
topology. Each link carries a value in $[q]$, copied at its two modes, so
that the index of mode $k$ is the tuple of the values of its links. The
tensor $\mathcal X_H$ is constant on the entries where the two copies of
every link agree, and zero elsewhere. Across a cut $A$, each link that
crosses $A$ contributes an identity of size $q$, so the spectrum of
$\mathcal X_H$ is flat, of rank $q^{c_H(A)}$, where $c_H(A)$ is the number
of links across $A$. On a tree topology, each link is transmitted along the
path between its two modes, and a bond that transmits $m$ links has
dimension $q^m$. A core through which $\ell$ links pass then has
$q^{2\ell}$ entries, and at least a constant fraction of this in every
network within the tolerance. The storage is thus governed by the largest
number of links through one vertex, and minimizing this number amounts to
computing the treewidth of the line graph of $H$, which is
NP-hard~\cite{bodlaender_treewidth_2025}. The proof is given in
\cref{app:known-spectra}.

In the worst case, the search over topologies is therefore hard in two ways:
it needs exponentially many spectra, and, measured in the order, it
remains NP-hard when all the spectra are known. A search can only do better on the tensors that it meets
in practice, by exploiting their structure. This is the role of the policy
network of \textsc{TenParse}.

\section{TenParse: learning-guided structure search}\label{sec:method}

In this section, we describe \textsc{TenParse}, the learning-guided solver
of~\eqref{eq:approx-tnss}. By \Cref{sec:laminar}, every laminar family is
obtained from the empty family, which represents the dense tensor, by
inserting its cuts one at a time~(\Cref{fig:cuts}). We model this construction as a
deterministic Markov decision process (MDP), defined in \Cref{sec:mdp}.
The rest of the section describes how \textsc{TenParse} learns to solve it.

\subsection{\cref{eq:approx-tnss} as a Markov decision process}\label{sec:mdp}

Given a tensor $\mathcal{X}$, a tolerance $\varepsilon$, and a cut budget $K$, we formalize~\eqref{eq:approx-tnss} as a finite, deterministic Markov decision
process $\mathcal{M}=(\mathcal{S},\mathcal{A},T,R,s_0)$~\cite{puterman_markov_1994,sutton_reinforcement_2018}.

\paragraph{States}
A state $s$ represents the topology built so far. Formally,
$s=(\mathcal{F}_s,z_s)$ consists of the family
$\mathcal{F}_s\in\mathcal{L}_d^K$ that encodes it and a flag
$z_s\in\{0,1\}$ that records whether the player has stopped; $s$ is
terminal if $z_s=1$. The game starts from $s_0=(\emptyset,0)$ and ends
when the player stops.
\paragraph{Actions}
A move either inserts a new cut or stops. The cuts that may be inserted
at $s$ are
\begin{equation}\label{eq:actions}
  \mathcal{A}_{\mathrm{cut}}(s)
  =\bigl\{A\in\mathcal{C}_d\setminus\mathcal{F}_s:\
  \mathcal{F}_s\cup\{A\}\in\mathcal{L}_d^K\bigr\},
\end{equation}
that is, the cuts that keep the family laminar without exceeding the
budget. The available actions are
$\mathcal{A}(s)=\mathcal{A}_{\mathrm{cut}}(s)\cup\{\mathrm{STOP}\}$.

\paragraph{Transitions}
Moves are deterministic: inserting $A$ gives
$T(s,A)=(\mathcal{F}_s\cup\{A\},0)$, and stopping gives
$T(s,\mathrm{STOP})=(\mathcal{F}_s,1)$.

\paragraph{Reward}
The reward is received only at a terminal state. Its family
$\mathcal{F}$ is scored by its compression,
\begin{equation}\label{eq:payoff}
  \rho(\mathcal{F})=\frac{\log\bigl(D/\min\{S_\varepsilon(\mathcal{F}),D\}\bigr)}{\log D}
  \in[0,1],
\end{equation}
where $S_\varepsilon(\mathcal{F}):=S_\varepsilon(G_{\mathcal{F}})$ is the
storage of~\eqref{eq:certificate}, computed by the rank allocation of
\Cref{sec:evaluation}.

\paragraph{Optimal value}
The value of a state is the best payoff among the families that can be
completed from it:
\begin{equation}\label{eq:bellman}
  V^\star(s)=
  \begin{cases}
    \rho(\mathcal{F}_s), & s\ \text{terminal},\\[2pt]
    \max_{a\in\mathcal{A}(s)} V^\star\bigl(T(s,a)\bigr), & \text{otherwise}.
  \end{cases}
\end{equation}

This is the Bellman optimality equation of
$\mathcal{M}$~\cite{sutton_reinforcement_2018}. For small $d$, it can be solved
exactly by enumerating $\mathcal{L}_d^K$, as in~\cite{guo_tensor_2026}.

\paragraph{Learning setup}
Beyond small orders, enumeration is out of reach (\Cref{rem:count}). We
therefore learn to play the game, following AlphaZero~\cite{silver_general_2018} and CLP \cite{bourdais_discovering_2025}.
AlphaZero combines a neural network with a tree search: the network
proposes moves and predicts the outcome of a position, the search uses
these predictions to explore only promising moves, and its results are used
in turn to train the network. 

\textsc{TenParse} therefore has three components:
\begin{itemize}
\item a \emph{reward evaluation}, which scores a terminal topology (\Cref{sec:evaluation});
\item a \emph{policy--value network}, which conditions on the current state to output a probability
  distribution over the next moves and predicts the payoffs
  (\Cref{sec:network});
\item an \emph{online search}, which plays the game on each new tensor, using the policy as a prior (\Cref{sec:search}). As in AlphaZero, it is a Monte Carlo tree search (MCTS).
\end{itemize}

\Cref{fig:overview} shows how they interact. Each simulation descends the
search tree with the policy as a prior and expands a new state (a). The
network scores its moves from the spectra observed so far (b). Promising
families are evaluated numerically (c), and the new spectra are stored and
returned to the network (d). The network is trained offline
(\Cref{sec:offline}).

\input{fig_tenparse_overview}

\subsection{Reward evaluation}\label{sec:evaluation}

Evaluating the reward~\eqref{eq:payoff} of a family is the expensive step
of \textsc{TenParse}: it requires the spectra of every cut in the family. This subsection describes how these spectra are
acquired, how a family is scored, and how the final tensor network is built.

\paragraph{Spectral cache}
Exact spectra are computed on demand. When the search needs the spectrum
of a cut, it computes it once and stores it in the spectral cache. Let
$\mathcal{Q}_m\subseteq\mathcal{C}_d$ be the set of cuts whose spectra
are stored after the $m$-th numerical evaluation. Initially,
$\mathcal{Q}_0$ consists of the singleton cuts. When a family
$\mathcal{F}$ is selected for evaluation, only its missing spectra are
computed, and
\begin{equation}\label{eq:cache}
  \mathcal{Q}_{m+1}=\mathcal{Q}_m\cup\mathcal{F}.
\end{equation}

\paragraph{Rank allocation}
Once all spectra of family $\mathcal{F}$ are available, its bond dimensions
are chosen by solving, approximately, the rank allocation problem that
defines $S_\varepsilon(G_{\mathcal{F}})$ in~\eqref{eq:certificate}
(\cref{app:evaluation}). It is a conservative approximation: the allocated
network is more accurate than required, and $G_{\mathcal{F}}$ may reach a
higher compression ratio after construction and rounding.

\paragraph{Construction and rounding}
After the search ends, only the evaluated families with the highest scores are constructed. Each is built by successive
orthogonalized splits with the allocated ranks, as in the hierarchical
SVD~\cite{grasedyck_hierarchical_2010}. It is then rounded bond by bond with local SVDs
in orthogonal form~\cite{oseledets_tensor-train_2011}. Rounding controls the actual error. It can therefore lower the ranks within the slack left by the allocation. The
network kept is the one with the smallest total storage after rounding.

\begin{remark}
\label{rem:semibandit}
In our setting, rank allocation captures more than just the payoff of a
family: it also gives the spectrum of each of its cuts, which carries more
information about the tensor itself. In combinatorial bandits, such feedback is
called semi-bandit~\cite{audibert_regret_2013,chen_combinatorial_2013}. \textsc{TenParse} uses this growing spectral context to improve its policy and value predictions, as described in \Cref{sec:network}.
\end{remark}

\subsection{Policy--value network}\label{sec:network}

The network guides the search: it suggests the next moves and estimates
how good a state is. A natural design would treat every action as a
class, but there are up to $2^{d-1}$ actions~\eqref{eq:actions}, so the
output layer would grow exponentially with $d$. We instead represent the
state as a sequence of tokens, one per mode and one per cut, processed by
a transformer, and we factorize the action space. Since neither the
tokens nor this factorization has a fixed size, the same network applies
to tensors of any order and mode sizes.

\subsubsection{Features for the policy--value network}

To score moves and evaluate states, the network requires information about
$\mathcal{X}$. It receives two kinds: the precomputed features
$\Phi(\mathcal{X})$ and the spectral context
$\Sigma(\mathcal{F}_s,\mathcal{Q}_m)$.

\paragraph{Precomputed features}\label{sec:Features}
Before the search, \textsc{TenParse} computes two inexpensive features of
$\mathcal{X}$, denoted $\Phi(\mathcal{X})$. First, it compresses each
mode of $\mathcal{X}$ with an independent random matrix. This gives a
much smaller tensor, the \emph{sketch}. The spectrum of a cut of the
sketch is obtained from a small Gram matrix and serves as a low-cost
descriptor of the cut; we call it the \emph{signature} of the cut.
Second, it computes mode-alignment features from the leading singular
vectors of each mode. They indicate cheaply which modes interact. Both
enter the correction term of the policy~\eqref{eq:factorized}.

\paragraph{Spectral context}

As explained in \Cref{rem:semibandit}, evaluations reveal spectra that can
inform later decisions. To use them, we select at each state $s$ a set of
cuts, the spectral context $\Sigma(\mathcal{F}_s,\mathcal{Q}_m)$, and give
the network their cached spectra if available. It consists first of the cuts of
$\mathcal{F}_s$. It is then completed, up to a fixed number, by other cuts
of $\mathcal{Q}_m$. Cuts compatible with $\mathcal{F}_s$ come first, and
among them the most recently cached.

\subsubsection{State encoding}\label{sec:encoding}
After $m$ evaluations, the network receives the observation
\begin{equation}\label{eq:observation}
  o_m(s)=\bigl(\mathcal{F}_s,\ \mathbf{n},\ \varepsilon,\ K;\
  \Phi(\mathcal{X}),\ \Sigma(\mathcal{F}_s,\mathcal{Q}_m)\bigr),
\end{equation}
where $\mathbf{n}=(n_1,\dots,n_d)$ collects the mode sizes,
$\Phi(\mathcal{X})$ the precomputed features of \Cref{sec:Features}, and
$\Sigma(\mathcal{F}_s,\mathcal{Q}_m)$ the spectral context. The state is given to the network as a set of tokens. Each mode $k$ has a
\emph{mode token}, which holds $n_k$ and the spectral tail of $\{k\}$. Each
cut of the spectral context has a \emph{cut token}, which holds the sizes
of its two sides and, when it is known, its spectral tail. A global token
holds the tolerance $\varepsilon$ and the cut budget $K$. Each type of token has its own input layer. All tokens are then
processed by a transformer~\cite{vaswani_attention_2023}, whose attention is biased
by inclusion between modes and cuts. It returns
vectors of a common dimension: $h_0$ for the global token, $h_k$ for
mode $k$, and $h_v$ for the cut token of each vertex $v$ of
$G_{\mathcal{F}_s}$, with $h_{[d]}=h_0$ at the root.

\subsubsection{Policy network}
\paragraph{Factorization of the action space}\label{subsec:policy}
A cut $A$ compatible with $\mathcal{F}_s$ is determined by two choices: the
vertex $v$ of $G_{\mathcal{F}_s}$ that it splits, namely the smallest one
that strictly contains $A$, and the children and modes of $v$ that move into
$A$. In \Cref{fig:policy}, $A=\{1,2\}$ splits $v=\{1,2,3\}$ and takes its
child $\{1\}$ and its mode~$2$. The number of outputs of the policy thus
grows linearly with $d$, whereas the number of cuts grows exponentially.

\paragraph{Architecture}
Three heads compute the logit of $A$ from the vectors of
\Cref{sec:encoding}:
\begin{enumerate}
\item \emph{Vertex Head:} each vertex $v$ that can be split receives a
  probability $\nu_\theta(v\mid s)$, computed from $h_v$;
\item \emph{Split Head:} each $x\in C(v)\cup P(v)$ receives a probability
  $q_x$ of moving into $A$, computed from $h_v$ and $h_x$, where $h_x$
  comes from the cut token of $x$ if $x$ is a child, and $h_x:=h_k$ if
  $x$ is the mode $k$;
\item \emph{Correction Head:} a term $b_\theta(A,s)$ is computed from the sketch
  signature and the alignment descriptors of $A$ (\Cref{sec:Features}).
\end{enumerate}
With $m_{A,x}=1$ if $x\subseteq A$ and $m_{A,x}=0$ otherwise, the logit
of $A$ is
\begin{equation}\label{eq:factorized}
  \ell_\theta(A\mid s)=
  \underbrace{\log \nu_\theta(v\mid s)}_{\text{vertex}}
  +\underbrace{\sum_{x\in C(v)\cup P(v)}\log\bigl(q_x^{\,m_{A,x}}(1-q_x)^{1-m_{A,x}}\bigr)}_{\text{split}}
  +\underbrace{b_\theta(A,s)}_{\text{correction}},
\end{equation}
and the logits are normalized over the candidate cuts. The factorization
lets the network score any cut, for any order $d$. For larger $d$, scoring every cut would be too costly. \textsc{TenParse} scores  $256$ candidates at each visit of a state. The set changes from one visit to the next. A cut left out once can still be proposed later, or inserted from another state.

\input{figures/policy}
\paragraph{Stop policy}
A fourth head, the \emph{stop head}, computes from $h_0$ a probability
$\omega_\theta(s)$ of stopping, equal to $1$ when no cut can be inserted.
The policy is then
\begin{equation}\label{eq:policy}
  \pi_\theta(\mathrm{STOP}\mid s)=\omega_\theta(s),\qquad
  \pi_\theta(A\mid s)=\bigl(1-\omega_\theta(s)\bigr)\,
  \frac{\exp\ell_\theta(A\mid s)}{\sum_{A'}\exp\ell_\theta(A'\mid s)},
\end{equation}
where $A'$ ranges over the candidate cuts.

\subsubsection{Value network}
Two scalar heads act on the global token and estimate
\begin{equation}\label{eq:heads}
  v_\theta(s)\approx V^\star(s),\qquad u_\theta(s)\approx\rho(\mathcal{F}_s),
\end{equation}
that is, the best payoff reachable from $s$ and the payoff of stopping
immediately.

\subsection{Online search}\label{sec:search}

\subsubsection{Monte Carlo tree search (MCTS)}

On a new tensor, \textsc{TenParse} plays the game with the MCTS of
AlphaZero~\cite{silver_mastering_2017,silver_general_2018}. The search tree is rooted at
$s_0$. For a state $s$ of the tree and
$a\in\mathcal{A}(s)$, let $N(s,a)$ be the number of visits of $a$ at $s$,
let $N(s)=\sum_{a}N(s,a)$, and let $Q(s,a)$ be the mean value found below
$(s,a)$, with $Q(s,a)=v_\theta(T(s,a))$ if $N(s,a)=0$. Each simulation
consists of four steps~\cite{browne_survey_2012}.
\begin{enumerate}
\item \emph{Selection.} Starting from $s_0$, actions are selected by
  \begin{equation}\label{eq:puct}
    a=\operatorname*{arg\,max}_{a\in\mathcal{A}(s)}
    \Bigl[\,Q(s,a)+c\,\pi_\theta(a\mid s)\,\frac{\sqrt{N(s)}}{1+N(s,a)}\Bigr],
    \qquad c>0,
  \end{equation}
  until a state not yet in the tree is reached.
\item \emph{Expansion.} This state is added to the tree.
\item \emph{Evaluation.} It is assigned a value, by the value network or by
  a numerical evaluation, depending on the inference mode (\Cref{sec:modes}).
\item \emph{Backpropagation.} The value is propagated to its ancestors,
  and $N$ and $Q$ are updated.
\end{enumerate}
The prior $\pi_\theta$ enters~\eqref{eq:puct} through the exploration
term. This term is large for the actions preferred by the prior and
decays with $N(s,a)$. The selection is driven by the prior at
first, and by the values $Q$ as visits accumulate. After the last
simulation, the best evaluated families are built and rounded
(\Cref{sec:evaluation}).

\subsubsection{Inference modes}\label{sec:modes}

The cost of a search is dominated by the evaluation of terminal families.
The heads~\eqref{eq:heads} are inexpensive proxies for it: $v_\theta$ for
the value of a state, and $u_\theta$ for the reward evaluation. Relying
more or less on these proxies gives several inference modes, which trade
running time for compression. We define three:

\begin{itemize}
\item \textbf{Full mode.} The value network is not used in the evaluation
  step. Each new state is completed greedily with $\pi_\theta$ until a
  terminal state, which is then evaluated by the rank allocation. The
  spectral cache grows quickly, but the simulations are slower.
\item \textbf{Fast mode.} Unless a terminal state is expanded, that is,
  unless the player chooses to stop, new states are evaluated by the
  value network only. This mode is the fastest, but the spectral cache
  grows slowly, so the network receives less information about $\mathcal{X}$.
\item \textbf{$p$-mode.} Each simulation uses the full mode with
  probability $p$, and the fast mode otherwise. The parameter $p$
  controls the trade-off between running time and compression.
\end{itemize}

In this paper, we use the full mode and the $p$-mode with $p=1/2$.

\subsection{Training}\label{sec:offline}

\subsubsection{Exact targets for small orders}\label{sec:offtraining}

The network is trained once, before any online search, on targets given
by exact solutions for small orders.

For $d\le5$, \eqref{eq:bellman} is solved exactly by enumeration
over $\mathcal{L}_d^K$~\cite{guo_tensor_2026}, each terminal family being scored by the rank
allocation of \Cref{sec:evaluation}. The targets are thus exact for the score
computed by this allocation. Every state $s$ then receives the
targets $V^\star(s)$ and $\rho(\mathcal{F}_s)$. The policy is trained to favor
the set $\mathcal A_+(s)$ of cut actions that attain the optimal value.
These games are the planted games of
\Cref{sec:training}.

\subsubsection{Self-play}\label{sec:selfplay}
For large $d$, the exact targets of \Cref{sec:offtraining} are out of reach.
The network is then trained on data produced by the search itself, as in
AlphaZero~\cite{silver_general_2018}. This is expert
iteration~\cite{anthony_thinking_2017}: the search improves the policy, and the
network learns to reproduce the improved policy. We use self-play for
two purposes. First, it pretrains the network on synthetic tensors of larger
order, where exact targets are unavailable. Second, it can fine-tune the network on a given class of
tensors, when a better performance is needed on this class. Each round of self-play has
four steps.
\begin{enumerate}
\item \emph{Play.} A batch of tensors is solved by MCTS with the current
  network.
\item \emph{Targets.} Each state $s$ of a search tree gives the value target
  \begin{equation}\label{eq:selfplay}
    \hat V(s)=\max_{\mathcal{F}\in\mathcal{E}(s)}\rho(\mathcal{F}),
  \end{equation}
  the best payoff among the families $\mathcal{E}(s)$ evaluated below $s$,
  and the policy target $\mathcal A_+(s)$, the cuts that lead to it. When
  $\mathcal{F}_s$ was evaluated, $\hat\rho(s)=\rho(\mathcal{F}_s)$ is also a
  target for $u_\theta$. 
\item \emph{Training.} The network minimizes the average over the
  collected states of
  \begin{equation}\label{eq:loss}
    \begin{aligned}
    \mathcal{L}_s(\theta)={}&-\log\!\left(\sum_{a\in\mathcal A_+(s)}\bar\pi_\theta(a\mid s)\right)\\
    &+\lambda_V\bigl(v_\theta(s)-\hat V(s)\bigr)^2
    +\lambda_u\bigl(u_\theta(s)-\hat\rho(s)\bigr)^2
    +\mathcal L_{\mathrm{aux}}(s),
    \end{aligned}
  \end{equation}
  where $\bar\pi_\theta$ is normalized over candidate cuts, excluding STOP,
  and $\lambda_V,\lambda_u>0$ weight the value terms. Auxiliary losses
  $\mathcal L_{\mathrm{aux}}$ supervise the factorized cut proposal and the
  stop head.
\item \emph{Arena.} The new network and the current one solve the same
  held-out batch of tensors. The new network replaces the current one
  only if it obtains better payoffs, as in AlphaGo Zero~\cite{silver_mastering_2017}.
\end{enumerate}

\section{Experimental setup}\label{sec:setup}

This section describes the training of \textsc{TenParse}, the benchmarks,
the methods it is compared with, and the protocol common to all experiments
of \Cref{sec:results}.

\subsection{Training}
\subsubsection{Training data}\label{sec:training}
\textsc{TenParse} is \textbf{trained on synthetic tensors only}. Each training game
consists of a tensor $\mathcal X$ and a tolerance
$\varepsilon\in\{0.03,0.05,0.10\}$. The tensor is \emph{planted}: it is the
contraction of a tree tensor network with random cores. Its order ranges from
$3$ to $8$, and its mode sizes from $2$ to $6$. The planted trees are drawn
from several families. To include
tensors without an exact tree structure, some planted tensors are
perturbed by noise or summed with other planted tensors. The planted tree is not used as a training target : for $\varepsilon>0$, another topology may have less
storage. For $d\le5$, the games are solved exactly by~\eqref{eq:bellman}; for
larger orders, the targets come from self-play (\Cref{sec:selfplay}).

\subsubsection{Training protocol}\label{sec:protocol}
The encoder of \Cref{sec:network} is a pre-normalized
transformer~\cite{xiong_layer_2020} with six blocks, embedding dimension $192$, four
heads, and feed-forward width $384$ (GELU, no dropout), for about $2.17$
million parameters. It is trained from scratch on the planted games of
\Cref{sec:training}: first by supervised learning on games with $d\le5$ (\Cref{sec:offtraining}), then by self-play (\Cref{sec:selfplay})
on games of increasing order. Each round solves $24$ new games, and the
updates mix at most $192$ self-play games with $192$ exact ones. A new
network replaces the current one only if it passes the calibration and arena
tests, both run on planted games disjoint from the evaluation data. We use
AdamW~\cite{loshchilov_decoupled_2019} with weight decay $10^{-4}$, batches of $8$
states, gradients clipped to unit norm, and learning rates $3\times10^{-6}$
for the encoder and $3\times10^{-5}$ for the heads during self-play. Training
runs on an Apple M3 Ultra (32 CPU cores, 512~GB) with twelve workers.
\subsection{Evaluation}

\subsubsection{Evaluation data}
The evaluation data cover a broad range of scientific domains. They
include simulations of turbulent and compressible flows
(PDEBench~\cite{takamoto_pdebench_2022}, JHTDB~\cite{li_public_2008},
The Well~\cite{ohana_well_2024}), climate and weather data
(ERA5~\cite{hersbach_era5_2020,rasp_weatherbench_2024},
NEX-GDDP-CMIP6~\cite{thrasher_nasa_2022}), plasma
turbulence~\cite{paischer_gyroswin_2025} and fusion
equilibria~\cite{michoski_fusion_2026}, combustion~\cite{frascino_dns_2025},
and tensors from quantum many-body physics and quantum
chemistry~\cite{sun_recent_2020}. They also include measured data:
hyperspectral images~\cite{noauthor_hyperspectral_nodate},
wind-tunnel~\cite{bossuyt_wind_2018} and
accelerator~\cite{hoover_five-dimensional_2023} measurements, and joint
distributions of tabular
records~\cite{cios_spect_2001,vergara_gas_2012}.
Synthetic tensors, the analytical functions of
HiST~\cite{guo_hierarchical_2026}, and the small instances of
CADET~\cite{guo_tensor_2026} complete this set. In total, the benchmark
collection draws on seventeen distinct scientific data sources across twelve
application domains, complemented by synthetic and analytical benchmarks,
with tensor orders ranging from $3$ to $20$. \Cref{app:data} details each
source: \cref{tab:ext-sources} lists the external datasets and
\cref{tab:gen-sources} the generated physical families, with the stored
quantity and the tensor shapes.

\subsection{Evaluation protocol}\label{sec:eval-protocol}

We compare \textsc{TenParse} with two methods: CADET~\cite{guo_tensor_2026} solves
\cref{eq:approx-tnss} exactly by enumeration and gives the optimal reference
for $d\le8$. HiST~\cite{guo_hierarchical_2026} is the state of the art for larger
orders. HiST can also reshape the tensor, by splitting each mode into several
smaller ones. We turn this option off: reshaping transforms the tensor before
the search, it is not part of the search itself, and it could be applied
before \textsc{TenParse} in the same way. All methods receive the same
tensors and the same tolerance $\varepsilon$,
and their outputs are treated
in the same way. Each returned network is first simplified by merging cores
whenever this reduces the storage without changing the tensor.
Both methods also round their network within the error left below
$\varepsilon$, each with its own procedure. We then check
its error, and report its compression ratio $D/\mathrm{stor}$ and its running
time. All methods run on the
workstation of \Cref{sec:protocol}, with one worker and one thread, and the
timings do not include the training of \textsc{TenParse}.
Running times are wall-clock times, from the dense tensor to the
returned network. For \textsc{TenParse}, they include the precomputed
features, the spectra, network inference, construction, rounding, and the
final error check; for HiST, they include its initialization. Each method is run
with several random seeds, and we report the median over seeds for each
instance. Unless stated otherwise, \textsc{TenParse} uses $32$ simulations in
the $p=1/2$ mode.

\section{Experimental results}\label{sec:results}

This section shows that a single network, trained once on synthetic tensors,
nearly matches exhaustive search where it is tractable, at a small fraction
of its cost (\Cref{sec:res-cadet}). It also outperforms the state of the art
method on scientific data it has never seen
(\Cref{sec:res-real}). Each of its components contributes to
this performance (\Cref{sec:res-ablation}).

\subsection{Small orders: comparison with exhaustive search}\label{sec:res-cadet}

\begin{figure}[t]
\centering
\includegraphics[width=\textwidth]{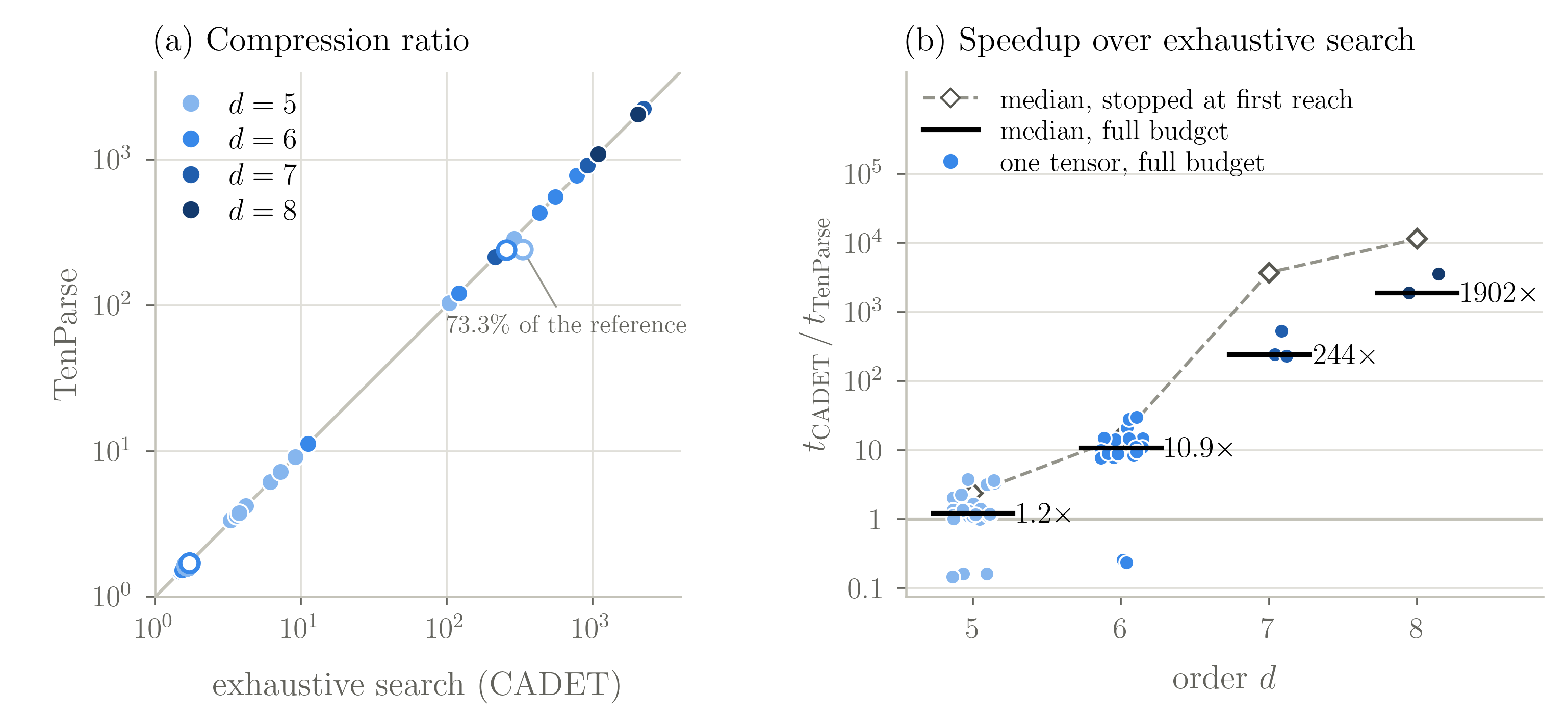}
\caption{\textsc{TenParse} against exhaustive search (CADET~\cite{guo_tensor_2026})
for $d=5,\dots,8$. (a)~Compression ratio. Each point is one instance. Filled
markers: reference topology found; open markers: below the optimum.
(b)~Speedup. Points and bars: instances and their median when the full
simulation budget is charged. Dashed line: median when the search is stopped
at the first simulation that reaches the optimum.}
\label{fig:cadet}
\end{figure}

For small orders, \cref{eq:approx-tnss} can be solved exactly by
enumeration, up to the rank allocation of \cref{app:evaluation}.
CADET~\cite{guo_tensor_2026} is such an exact solver: it computes the spectrum of
every cut and scores every topology. We use its solutions as a reference.
Both methods score topologies with the same rank allocation, so the
optimum is that of this score.
The benchmark contains $51$ instances of real and synthetic data, with orders
from $5$ to $8$, and \textsc{TenParse} is run with five seeds on each. It matches exhaustive search on $37$ instances (\Crefnp{fig:cadet}(a)), and
comes within $1\%$ of it on $48$. Of the remaining three, one is
within $2\%$. The other two, hyperspectral images of orders $5$ and $6$,
reach $73\%$ and $94\%$ of the optimum.

\Cref{fig:cadet}(b) shows the cost of reaching this reference. Exhaustive
search pays twice: it computes the spectrum of every cut, and it scores every
topology. For small orders, the first cost dominates, and both methods spend
most of their time computing spectra. The second cost grows
super-exponentially with $d$ (\Cref{rem:count}) and dominates for the larger
orders. \textsc{TenParse} avoids most of both: it computes up to ten times
fewer spectra and evaluates far fewer topologies. The learned
prior points to promising structures from the start, and the search refines
them only where needed. The speedup therefore grows with the order, from a
modest factor for $d=5$ to three orders of magnitude for $d=8$.

\textsc{TenParse} has no certificate of optimality: it stops when its budget
is spent, not when the optimum is found. Its running time is therefore that
of the full budget, and it remains $244$ times faster than
exhaustive search for $d=7$ and $1{,}902$ times faster for $d=8$. In
retrospect, the optimum is usually found long before the end of the budget
(dashed line in \Crefnp{fig:cadet}(b)). Beyond $d=8$, exhaustive search is out of reach,
whereas \textsc{TenParse} is not (\Cref{sec:res-planted}).

\subsection{Larger orders: planted games}\label{sec:res-planted}

For larger orders, the optimum is unknown, and we compare \textsc{TenParse}
with HiST~\cite{guo_hierarchical_2026}. We use $200$ planted games of orders $8$, $12$,
$16$, and $20$, generated independently of the training games. Training uses orders up to $8$, so orders $12$ to $20$ test the network
beyond its training range. The planted
tree is given to neither method, and each method is run with five seeds.
\textsc{TenParse} always satisfies the tolerance, as guaranteed by
\Cref{prop:bounds}. HiST exceeds it in $51$ of its $1{,}000$ runs, as its
authors also observe~\cite[Sects.~4.1 and~4.3]{guo_hierarchical_2026}. Compression ratios are compared on the 173 games for which all five
runs of both methods satisfy the tolerance.

\begin{figure}[t]
\centering
\includegraphics[width=\textwidth]{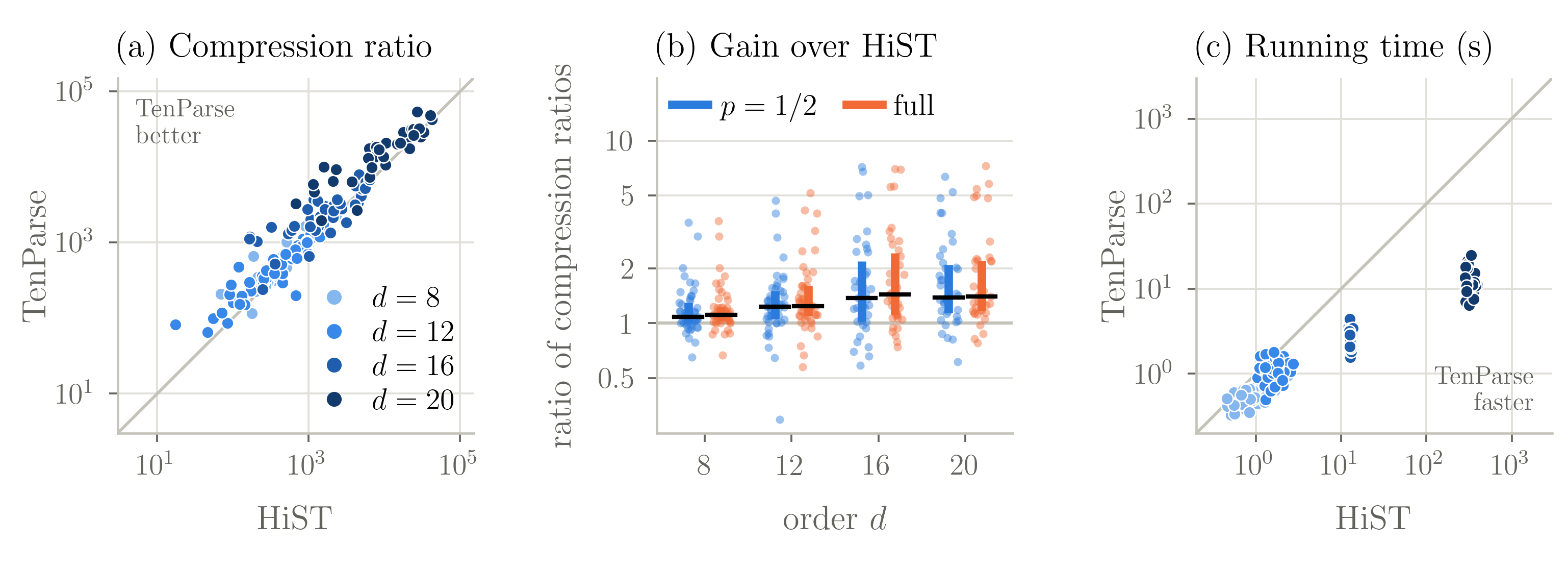}
\caption{\textsc{TenParse} against HiST~\cite{guo_hierarchical_2026} on $173$ planted
games, with $32$ simulations. Each point is one instance. (a)~Compression
ratio in the $p=1/2$ mode. (b)~Ratio of the two compression ratios, for both
inference modes. Bars: quartiles; black lines: medians. (c)~Running time in
the $p=1/2$ mode.}
\label{fig:planted}
\end{figure}

\textsc{TenParse} outperforms HiST on $137$ of the $173$ instances and
matches it on $5$ more (\Crefnp{fig:planted}(a) and \Crefnp{tab:planted}). Its
wins are large: the median gain is $22.8\%$ over all instances, and the
compression ratio is at least doubled on $28$ instances, up to a factor
$7.2$. Its losses are small: on the $31$ instances where HiST compresses
more, the compression ratio of \textsc{TenParse} is only $15\%$ lower in
median, and within $10\%$ on $11$ of them. The advantage of
\textsc{TenParse} grows with the order: the median gain is $8.2\%$ for
$d=8$, $22.8\%$ for $d=12$, and exceeds $37\%$ for $d=16$ and $d=20$
(\Crefnp{fig:planted}(b)).

\textsc{TenParse} is also faster for $d=8$, $12$, $16$, and $20$
(\Crefnp{fig:planted}(c)). For $d=20$, it takes $11$ seconds in median,
against $308$ seconds for HiST, while achieving a 38.7\% higher compression ratio.

The full mode evaluates every simulation numerically and raises the median
gain to $23.3\%$, at $3.0$ times the cost of the $p=1/2$ mode. The $p=1/2$
mode thus keeps most of the gain at a fraction of the cost.

\begin{table}[t]
\centering
\caption{\textsc{TenParse} against HiST~\cite{guo_hierarchical_2026} on planted games,
with $32$ simulations: wins, ties, and losses in compression ratio, median
gain, and median speedup. A speedup below one means that \textsc{TenParse}
is slower.}
\label{tab:planted}
\begin{tabular}{crlcrr}
\toprule
$d$ & Instances & Mode & W/T/L & Gain & Speedup\\
\midrule
8  & 49 & $p=1/2$ & 35/3/11 & $8.2\%$ & $1.57$\\
   &    & full    & 40/3/6 & $11.3\%$ & $0.60$\\
12 & 46 & $p=1/2$ & 37/2/7 & $22.8\%$ & $1.49$\\
   &    & full    & 39/1/6 & $23.9\%$ & $0.52$\\
16 & 39 & $p=1/2$ & 31/0/8 & $37.6\%$ & $4.47$\\
   &    & full    & 33/0/6 & $44.2\%$ & $1.60$\\
20 & 39 & $p=1/2$ & 34/0/5 & $38.7\%$ & $29.2$\\
   &    & full    & 35/0/4 & $40.4\%$ & $10.70$\\
\midrule
all & 173 & $p=1/2$ & 137/5/31 & $22.8\%$ & $2.43$\\
    &     & full    & 147/4/22 & $23.3\%$ & $0.81$\\
\bottomrule
\end{tabular}
\end{table}

\subsection{Real data benchmark}\label{sec:res-real}

The real-data benchmark is the most representative of applications. None of its tensors is
seen during training, which uses planted games only. In applications, such
tensors are usually compressed with a standard format, such as a tensor
train, or with a network designed by a domain expert.
\textsc{TenParse} instead selects the topology automatically, for each tensor.

\begin{figure}[t]
\centering
\includegraphics[width=\textwidth]{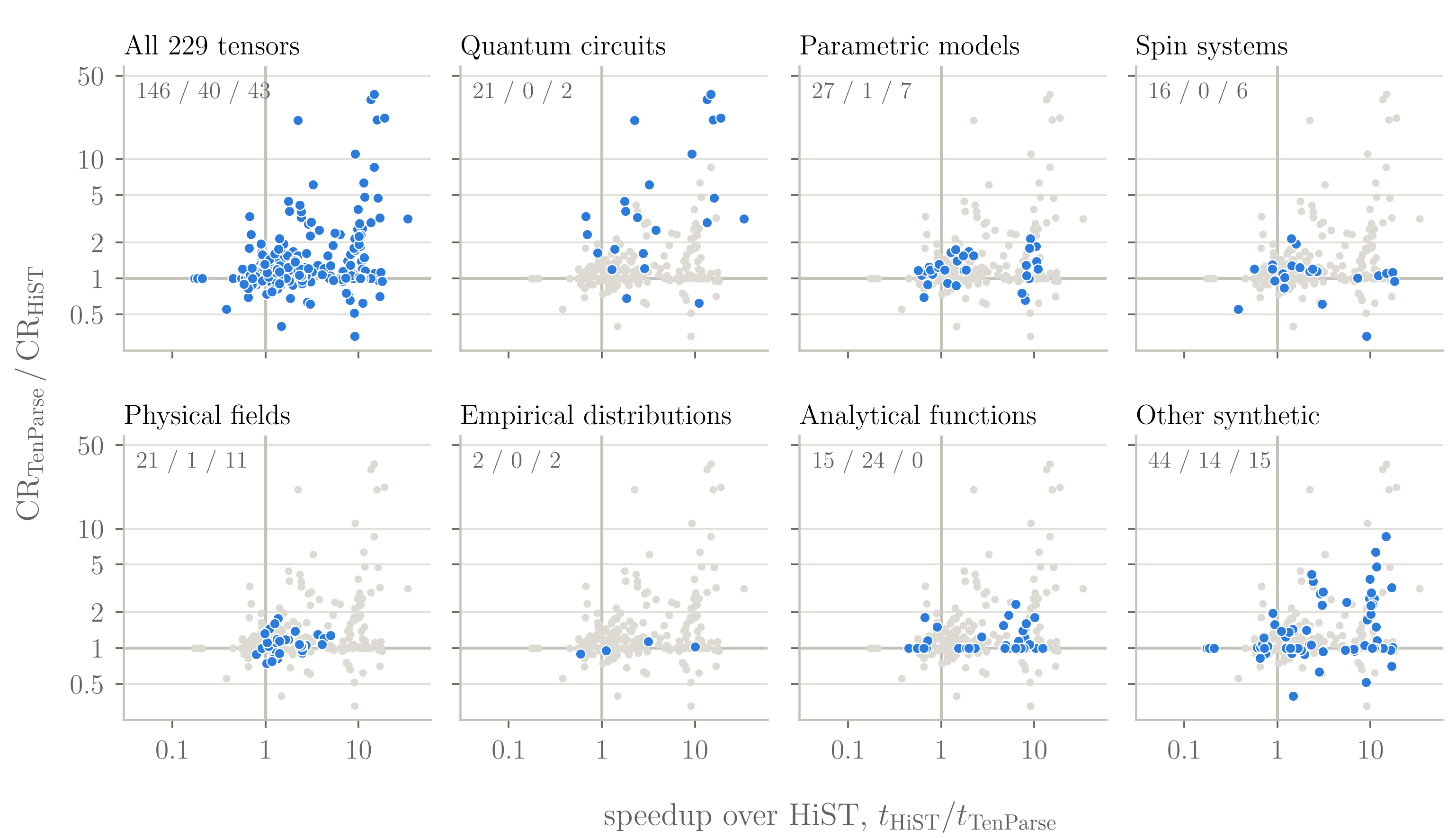}
\caption{\textsc{TenParse} against HiST~\cite{guo_hierarchical_2026} on $229$
instances, in the $p=1/2$ mode with $32$ simulations. Each point is one
instance, and each panel highlights one class. Above the horizontal line,
\textsc{TenParse} compresses more; to the right of the vertical line, it is
faster. The numbers are the wins, ties, and losses in compression ratio.}
\label{fig:real}
\end{figure}

With only $32$ simulations per tensor, \textsc{TenParse} improves the
compression ratio of HiST, without index reshaping, on $87$ of the $117$
scientific tensors ($74\%$), with a median gain of $17.6\%$
(\Crefnp{fig:real} and \Crefnp{tab:real}). Over all $229$ tensors, it
improves on $64\%$ and matches HiST on another $17\%$, with a median gain of
$13.4\%$; most ties come from the analytical functions. The gain is largest
on quantum circuits: \textsc{TenParse} wins on $21$ of $23$, and multiplies
the compression ratio by $3.26$ in median and up to $34.8$. Wins and losses are also asymmetric.
When \textsc{TenParse} wins, its compression ratio is $34\%$ higher in
median, and at least doubled on $35$ instances; when it loses, it is only
$11\%$ lower.

\textsc{TenParse} is also faster on $79\%$ of the instances, and both more
compressed and faster on $51\%$. Here again, the absolute differences are
informative: it saves more than a minute on $46$ instances, whereas its extra
cost is below one second on $41$ of the $47$ instances where it is slower.

The largest overheads occur on seven analytical functions of order $8$, where
HiST starts from a tensor train computed by TT-cross~\cite{oseledets_tt-cross_2010}. This
initialization is decisive for its running time: on four of these instances,
HiST completes in under five seconds from a tensor train, but does not finish
within sixty seconds from a Tucker decomposition. \textsc{TenParse}, in contrast,
requires no initial tensor-network decomposition and a fixed search budget, and remains competitive
across very different tensors.

\begin{table}[t]
\centering
\caption{\textsc{TenParse} against HiST~\cite{guo_hierarchical_2026} by class: wins,
ties, and losses in compression ratio, median gain, and median speedup.}
\label{tab:real}
\begin{tabular}{lrcrr}
\toprule
Class & Instances & W/T/L & Gain & Speedup\\
\midrule
Quantum circuits        & 23 & 21/0/2   & $226\%$  & $2.87$\\
Parametric models       & 35 & 27/1/7   & $20.0\%$ & $1.45$\\
Spin systems            & 22 & 16/0/6   & $12.1\%$ & $1.66$\\
Physical fields         & 33 & 21/1/11  & $6.8\%$  & $1.41$\\
Empirical distributions & 4  & 2/0/2    & $-1.1\%$ & $2.13$\\
\midrule
Scientific sources      & 117 & 87/2/28 & $17.6\%$ & $1.76$\\
Analytical functions    & 39 & 15/24/0  & $0\%$    & $2.73$\\
Synthetic               & 73 & 44/14/15 & $6.7\%$  & $2.20$\\
\midrule
All                     & 229 & 146/40/43 & $13.4\%$ & $2.06$\\
\bottomrule
\end{tabular}
\end{table}

\begin{remark}
For a comparison on the same order, we disabled reshaping in HiST. Turning
it on, with the recommended initialization settings, does not close
the gap: over 126 instances, \textsc{TenParse} compresses more on 72 and
matches HiST on 26.
\end{remark}

\subsection{Comparison with fixed formats}\label{sec:res-fixed}

In almost all applications of tensor networks to scientific computing, the
topology is fixed, usually a tensor train or a hierarchical Tucker format.
Many methods have been developed for these formats: solvers for partial
differential equations, sampling, randomized compression, and many others.
Most of them extend naturally to tree tensor networks. In this section, we
compare the compression ratio of \textsc{TenParse} with these fixed
topologies, on the benchmark of \Cref{sec:res-real}. The results are
summarized in \Cref{tab:fields-formats}. They motivate a broad adoption of
structure search, to unlock the full potential of tensor networks in
scientific computing.

\begin{table}[t]
\centering
\caption{Gain in compression ratio of \textsc{TenParse} over the best of TT,
Tucker, and HT on the $33$ physical fields ($\varepsilon=0.1$).
\textsc{TenParse} compresses more on $32$ fields and matches on the last.}
\label{tab:fields-formats}
\begin{tabular}{lrrr}
\toprule
Source & Fields & Median gain & Maximum gain\\
\midrule
CMIP6        & 8 & $+19\%$ & $+20\%$\\
Gyrokinetic  & 7 & $+11\%$ & $+21\%$\\
JHTDB        & 8 & $+70\%$ & $+150\%$\\
PDEBench     & 8 & $+12\%$ & $+13\%$\\
Tokamak      & 2 & $+2\%$  & $+4\%$\\
\midrule
All          & 33 & $+19\%$ & $+150\%$\\
\bottomrule
\end{tabular}
\end{table}
\subsection{Ablation study}\label{sec:res-ablation}
We now remove the components of \textsc{TenParse} one at a time, at
inference, with the network of \Cref{sec:protocol} kept fixed. The study uses
$24$  instances of orders $8$ to $20$ and $24$ physical instances of
order $8$, with five seeds. The full mode, with $32$ simulations, is compared
with three variants: the search without the network; the policy alone,
followed greedily without search; and the search with the observed spectra
hidden from the network.

\begin{figure}[t]
\centering
\includegraphics[width=\textwidth]{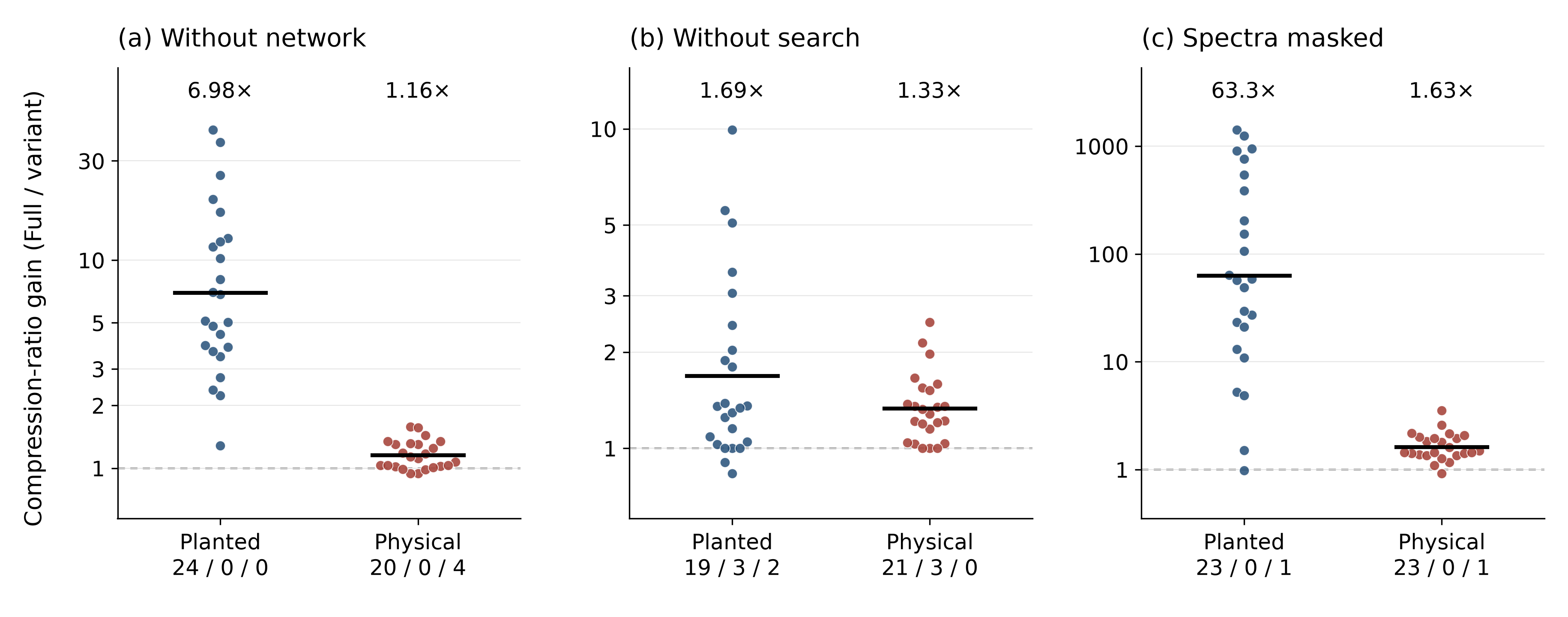}
\caption{Ablation study, with $32$ simulations and five seeds. Each point
is one instance: compression ratio of the full method divided by that of the
variant. Black bars and the factors above each group give geometric means;
the counts below give wins, ties, and losses of the full method.}
\label{fig:ablation}
\end{figure}

The three components play different roles, and each is needed: the prior
makes the search efficient, the search corrects the prior, and the observed
spectra inform both (\Cref{fig:ablation}). Without the network, the search
loses on all $24$  instances, by a factor $7.0$ in geometric mean, and
on $20$ of the $24$ physical ones, by $15.7\%$. The search improves on the
policy alone on $19$ planted and $21$ physical instances, by $68.8\%$ and
$33.5\%$ in geometric mean. The spectral context has the strongest effect:
hiding the observed spectra degrades the compression on $23$ of $24$
instances in each panel, by a factor $63.3$ on planted tensors and $1.63$ on
physical ones. One limitation of these variants is that they modify the trained network at inference: they measure how
much it relies on each component, not what a network retrained without it
would achieve.

\subsection{Discussion}\label{sec:further-discussions}

\paragraph{Tolerance}
The gain over HiST persists when the tolerance is tightened: on
twenty tensors, the geometric mean of the ratio of compression ratios
goes from $2.10$ at $\varepsilon=10^{-1}$ to $1.97$ at
$\varepsilon=10^{-3}$, a tolerance tighter than any seen in
training. On physical fields, the gain narrows
at $\varepsilon=10^{-3}$. This can be explained by noise in the data: below
the noise level, every topology tends to the dense tensor, and even an
exhaustive search shows that all topologies converge to the same size. Two extensions could lift this barrier. The first is to threshold each cut
spectrum at the noise level, estimated from the spectrum
itself~\cite{gavish_optimal_2014}. The second, in our view the most
important, is to relax the reconstruction constraint to a prescribed set of
observables of the tensor, such as linear functionals or contractions with
given operators. This is left for future work.

\paragraph{Beyond trees}
The search can also return networks with cycles. Some bonds of a tree are
expensive, because their cut has a large rank. We inhibit the corresponding
action and rerun the search, which returns a complementary tree. We then
merge the two by adding to the first tree a bond of the second: this closes
a cycle and lets the expensive bond take a smaller rank. The network is
refitted at the same tolerance. On seven real tensors (flows, a
hyperspectral image, and quantum ground states, $\varepsilon=0.05$), the
cycle compresses more than the best refitted tree on five, by $13\%$ in
median and up to $44\%$.

\paragraph{Transfer within a class and physical interpretability}
\begin{figure}[t]
\centering
\includegraphics[width=0.7\textwidth]{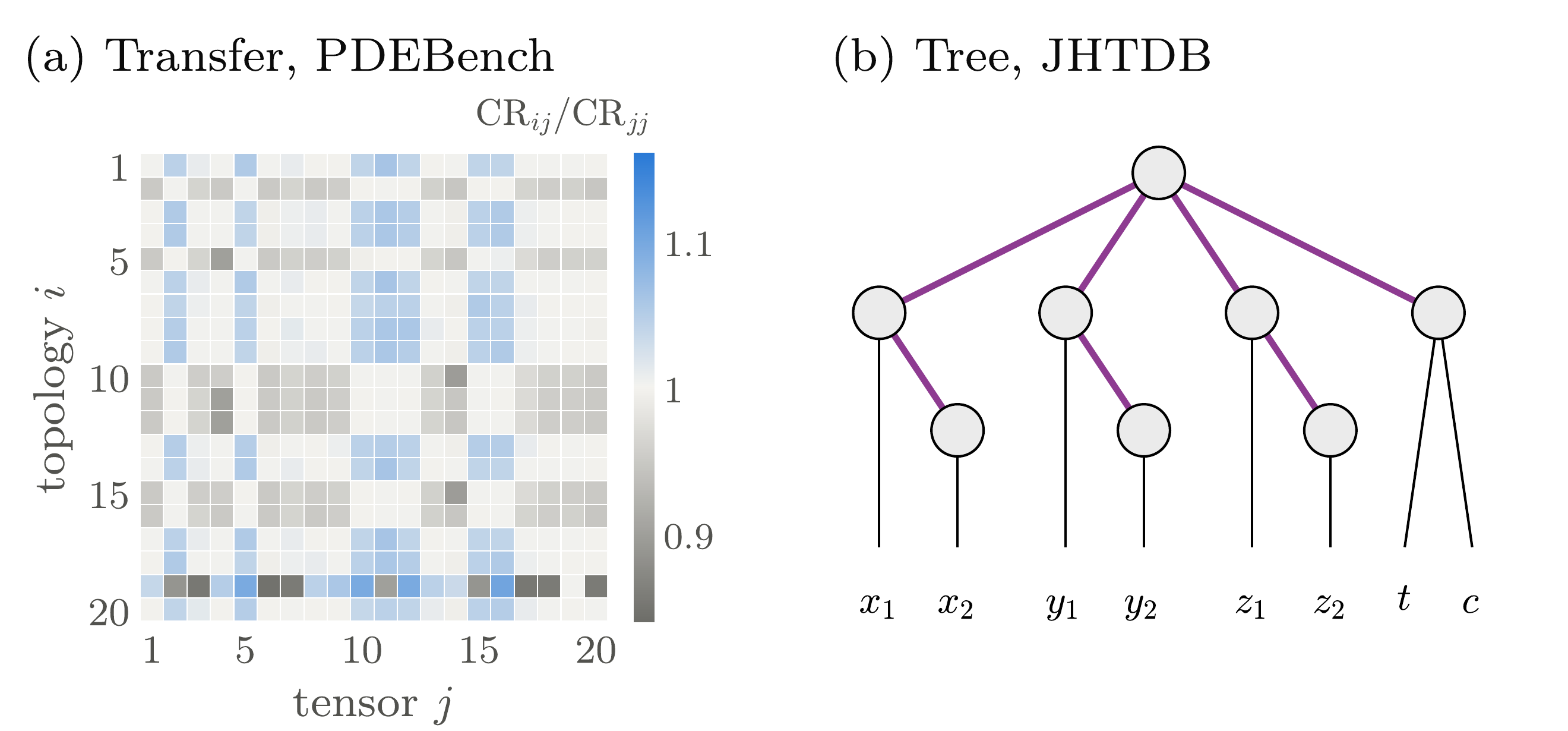}
\caption{Transfer within a class and interpretability. (a)~Ratio
$\mathrm{CR}_{ij}/\mathrm{CR}_{jj}$ on the $20$ PDEBench instances
($\varepsilon=0.1$), where $\mathrm{CR}_{ij}$ is the compression ratio of the
topology found on instance~$i$, applied to instance~$j$. The off-diagonal
ratios range from $0.85$ to $1.10$, and $366$ of the $380$ are within $10\%$
of~$1$. (b)~Tree returned by \textsc{TenParse} on JHTDB isotropic
turbulence.}
\label{fig:transfer}
\end{figure}
CADET and HiST report that a topology found on one tensor remains efficient
on tensors of the same source, within $10\%$ of a dedicated search for
HiST~\cite{guo_tensor_2026,guo_hierarchical_2026}. We observe the same on
PDEBench (\Cref{fig:transfer}): the topologies found on different instances
differ, but each of them, applied to the others, compresses almost as well
as their own. The returned trees can also be read. On isotropic turbulence, each tensor
stores the velocity on a $16^3$ cube, and each direction is split into a
coarse and a fine mode of size four. At all four instants, \textsc{TenParse}
gathers the two modes of each direction in one branch, and the only modes it
compresses alone are fine ones. This is the structure of the two-level
QTT-Tucker format~\cite{dolgov_two-level_2013}: a Tucker decomposition across
directions, whose factors are compressed across scales because the field is
smooth at the grid scale. The search finds it without being told which modes
belong together.

\paragraph{Initialization and guarantees}
Local search methods need an initial
network~\cite{hikihara_automatic_2023,li_permutation_2022,li_alternating_2023},
and HiST depends on its intermediate format~\cite[Sect.~5]{guo_hierarchical_2026}.
\textsc{TenParse} starts from the dense tensor; an available decomposition can
still help, by placing the spectra of its cuts in the cache. The search is
anytime, and exact in the limit: if every compatible cut has a positive
probability of being proposed, this probability is bounded below, since the
spectral cache takes finitely many values, and the exploration term
of~\eqref{eq:puct} eventually selects every action. The search then
evaluates every family of $\mathcal L_d^K$.

\paragraph{Limitations}
First, the network is small and trained from scratch: $2.17$ million
parameters, $3.7$ hours on one workstation, on synthetic tensors of orders
$3$ to $8$ with modes of size at most $6$. A much broader training, on
tensors generated on the fly by many physical models, could lead to a
foundation model for structure search; this was beyond our computational
resources. Second, the tensor is fully available, and each spectrum costs an
SVD of a matricization. Sketched or streaming
access~\cite{kressner_streaming_2023} and incomplete tensors would relax this
assumption.

\section{Conclusion}\label{sec:conclusion}
We have presented \textsc{TenParse}, a learning-guided method for the
structure search of tree tensor networks. The search is formulated as a
Markov decision process over laminar families of cuts, and solved by a Monte
Carlo tree search guided by a policy--value network, which conditions each
decision on the spectra observed during the search. A single network, trained
once on synthetic tensors, applies to tensors of any order and size. It is
near-optimal on small tensors, at a fraction of the cost of exhaustive
search, and competitive with the state of the art on larger planted and
scientific tensors.
This work addresses the compression of a fully available tensor. Natural
extensions include functional approximation, incomplete tensors, and
objectives other than storage, for which the same sequential formulation
applies with different observations and rewards.

\section*{Acknowledgments}
This material is based upon work supported by the Vannevar Bush Faculty Fellowship program (ONR award number N000142512035) and the Defense Advanced Research Projects Agency (DARPA) under Agreement No.\ HR00112490483. The authors thank Saikhanbileg Tsogtgerel for his assistance with early-stage
MCTS exploration and baseline prototyping, and Th\'{e}o Bourdais, Tuhin Sahai,
and Florian Wolf for helpful feedback and discussions.

\section*{Disclosure on AI use}
The research, its results, and the content of this manuscript are the
authors' own. Generative AI tools were used for language editing, to generate the pedagogical figures, and to check mathematical arguments. Only the proof of
Proposition~A.1 was fully proposed by a language model, guided by the authors to the reduction to use, and checked by the authors. The authors take full responsibility for all content.

\appendix

\section{NP-hardness of structure search}\label{app:nphard}
\begin{proposition}[NP-hardness of TNSS]\label{prop:nphard}
Given $\mathcal X$, a tolerance $\varepsilon\in(0,1)$, and a budget
$B\in\mathbb N$, deciding whether the optimal value of~\cref{eq:tnss} is at
most $B$ is NP-hard, already for $d=3$ and
$\mathcal X\in\{0,1\}^{n\times n\times n}$.
\end{proposition}

Throughout, $d=3$, $n_1=n_2=n_3=n\ge3$, and
$\|\mathcal X\|_\sigma:=\max_{\|x\|=\|y\|=\|z\|=1}
\langle\mathcal X,x\otimes y\otimes z\rangle$ is the spectral norm. We use the
classical identity~\cite[Sect.~7]{hillar_most_2013}
\begin{equation}\label{eq:nphard-rankone}
\min_{a,b,c\in\mathbb R^n}\|\mathcal X-a\otimes b\otimes c\|_F^2
=\|\mathcal X\|_F^2-\|\mathcal X\|_\sigma^2 .
\end{equation}

\begin{lemma}[A budget of $3n$ forces rank one]\label{lem:nphard-budget}
If $\mathrm{stor}(G,\mathbf r)\le3n$, every tensor of
$\mathrm{TN}(G,\mathbf r)$ is of the form $a\otimes b\otimes c$. The chain
with unit bond dimensions has storage $3n$ and contains all such tensors.
\end{lemma}

\begin{proof}
If a bond dimension is zero, $\mathrm{TN}(G,\mathbf r)=\{0\}$. Otherwise, a
core with three modes has $n^3>3n$ entries, and a core with two modes has
$n^2$ entries, to which the third mode adds at least $n$, more than $3n$
since $n\ge3$. Each mode thus lies on its own core, of at least $n$ entries;
any other core would add an entry, so there is none, and all bond dimensions
are one.
\end{proof}

\begin{lemma}[The tensor of a graph]\label{lem:nphard-graph}
Let $\Gamma=([p],E)$ be a graph with edges $e_1,\dots,e_m$, $m\ge1$, and
clique number $\omega$, and let $n\ge\max(p,m,3)$. Define
$\mathcal X_\Gamma\in\{0,1\}^{n\times n\times n}$ by
$(\mathcal X_\Gamma)_{i,j,\ell}=1$ if $e_\ell=\{i,j\}$, and $0$ otherwise.
Then $\|\mathcal X_\Gamma\|_F^2=2m$ and
$\|\mathcal X_\Gamma\|_\sigma^2=2(1-1/\omega)$.
\end{lemma}

\begin{proof}
Each edge gives two nonzero entries, hence $\|\mathcal X_\Gamma\|_F^2=2m$.
With $A_\ell=E_{ij}+E_{ji}$ for $e_\ell=\{i,j\}$,
$\langle\mathcal X_\Gamma,x\otimes y\otimes z\rangle
=x^\top\bigl(\sum_\ell z_\ell A_\ell\bigr)y$. The matrix is symmetric, so the
maximum over $x,y$ is $\max_{\|x\|=1}|\sum_\ell z_\ell\,x^\top A_\ell x|$,
and the maximum over $z$ follows from the Cauchy--Schwarz inequality:
\[
\|\mathcal X_\Gamma\|_\sigma^2=\max_{\|x\|=1}\sum_\ell(x^\top A_\ell x)^2
=4\max_{u\in\Delta}\sum_{\{i,j\}\in E}u_iu_j
=2\Bigl(1-\frac1\omega\Bigr),
\]
with $u_i=x_i^2$ in the simplex $\Delta$, by the Motzkin--Straus
theorem~\cite{motzkin_maxima_1965}; isolated vertices change nothing.
\end{proof}

\begin{proof}[Proof of \crefnp{prop:nphard}]
We reduce from \textsc{Clique}, which asks, given $\Gamma$ and $2\le k\le p$,
whether $\omega\ge k$, and is NP-complete~\cite{garey_computers_1979}. Take
$n=\max(p,m,3)$, $\mathcal X=\mathcal X_\Gamma$, and $B=3n$.
By~\eqref{eq:nphard-rankone} and \cref{lem:nphard-graph}, the best rank-one
approximation of $\mathcal X$ has squared relative error $q_\omega$, where
$q_j:=1-(1-1/j)/m$ decreases strictly, with
$q_{k-1}-q_k=1/\bigl(mk(k-1)\bigr)$. The interval
$[\sqrt{q_k},\sqrt{q_{k-1}})$ thus has length at least $1/t$, with
$t=2mk(k-1)$, and contains a rational $\varepsilon\in(0,1)$ of denominator
$t$. If $\omega\ge k$, then $q_\omega\le\varepsilon^2$, and the chain with
unit bond dimensions is feasible with storage $3n$. Otherwise,
$q_\omega>\varepsilon^2$, and by \cref{lem:nphard-budget} no network of
storage at most $3n$ is feasible. The tensor has $n^3$ entries, polynomially
many in the size of $\Gamma$.
\end{proof}

\section{Proof of \texorpdfstring{\Crefnp{lem:laminar}}{the laminar encoding lemma}}\label{app:laminar}

\begin{proof}[Proof of \Crefnp{lem:laminar}]
\textup{(i)} Up to the names of their vertices, admissible topologies are the
$[d]$-trees of~\cite{semple_phylogenetics_2003}. By the splits-equivalence
theorem~\cite{buneman_recovery_1971,semple_phylogenetics_2003}, a
$[d]$-tree is determined by its cuts, and the families of cuts that arise
are exactly those that are pairwise compatible. Two cuts
$A,B\in\mathcal C_d$ are compatible if one of $A\cap B$, $A\setminus B$,
$B\setminus A$, and $[d]\setminus(A\cup B)$ is empty; the last case is
impossible, since $A$ and $B$ would be disjoint halves of $[d]$ that both
contain mode~$1$. Compatible families in $\mathcal C_d$ are thus the laminar
ones. Finally, $G_{\mathcal F}$ is a $[d]$-tree with cuts $\mathcal F$: the
edge between $S$ and its parent induces $S$, and a vertex with at most two
neighbors and no mode would either equal its only child, or be the root,
covered by two disjoint halves of $[d]$.

\textup{(ii)} Since leaves carry modes, a non-admissible $G$ has a vertex $w$
without modes and with two edges, of bond dimensions $r_1\le r_2$, which
induce the same cut $A$. Contracting the core of $w$ into its neighbor
across the edge of dimension $r_2$ turns every network on $(G,\mathbf r)$
into a network that represents the same tensor on the tree $G'$ without
$w$, with bond dimension $r_1$ on the new edge. Hence
$\mathrm{TN}(G,\mathbf r)\subseteq\mathrm{TN}(G',\mathbf r')$, so
$\mathrm{err}_{\mathcal X}$ does not increase, and the sum
in~\eqref{eq:certificate} loses the term $\tau_A(r_2)^2$. The storage
decreases by $r_1r_2+c\,(r_2-r_1)>0$, where $c$ is the size of the core of
that neighbor divided by $r_2$. Repeating this yields an admissible pair,
feasible for~\eqref{eq:tnss} or~\eqref{eq:approx-tnss} whenever
$(G,\mathbf r)$ is, with smaller storage.

\end{proof}

\section{Data sources}\label{app:data}

\Cref{tab:ext-sources,tab:gen-sources} list the scientific tensors of
\cref{sec:setup}: the quantity stored, the order $d$, and the mode sizes. For some measured sources, these are
the sizes of the full arrays, and the solvers receive views of them. We write $2^{12}$ for twelve modes of size
two and $64^3$ for three modes of size $64$. Tabular and point data enter as
joint histograms with one mode per variable. Some instances are tensorized
views of a lower-order array; the view is part of the instance, and all
methods receive the same tensors.

\begin{table}[htbp]
\centering\setlength{\tabcolsep}{4pt}
\caption{External scientific sources.}\label{tab:ext-sources}
\begin{tabular}{@{}>{\raggedright\arraybackslash}p{128pt}>{\raggedright\arraybackslash}p{80pt}>{\raggedright\arraybackslash}p{145pt}@{}}
\toprule
Dataset & Quantity & Tensors ($d$: mode sizes)\\
\midrule
PDEBench, shallow water~\cite{takamoto_pdebench_2022} & water height & 3: $101\times128^2$\\
PDEBench, Navier--Stokes 3D~\cite{takamoto_pdebench_2022} & compressible flow & 5: $5\times11\times16^3$;\; 8: $5\times4^6\times16$\\
JHTDB, isotropic turbulence~\cite{li_public_2008} & velocity & 5: $8\times64^3\times3$ to $8\times512^3\times3$\\
JHTDB, MHD~\cite{li_public_2008} & velocity, magnetic field & 5: $8\times64^3\times6$;\; $16\times256^3\times10$\\
JHTDB, channel flow~\cite{li_public_2008} & velocity & 5: $8\times256^3\times3$\\
JHTDB, boundary layer~\cite{li_public_2008} & velocity, pressure & 5: $8\times96^3\times4$;\; $8\times256^3\times4$\\
ERA5 / WeatherBench2~\cite{hersbach_era5_2020,rasp_weatherbench_2024} & atmospheric reanalysis & 4: $40\times13\times64\times128$;\; 5: $5\times240\times4\times64\times128$\\
ERA5, height profiles~\cite{hersbach_era5_2020} & pressure on height levels & 4: $56\times19\times32\times64$\\
NEX-GDDP-CMIP6~\cite{thrasher_nasa_2022} & climate projections & 6: $4\times3\times4\times4\times32^2$;\; 8: $4\times3\times4\times2\times4\times3\times32^2$\\
Indian Pines~\cite{noauthor_hyperspectral_nodate} & hyperspectral radiance & 3: $145^2\times200$;\; 5: $5\times29\times5\times29\times200$\\
Pavia University~\cite{noauthor_hyperspectral_nodate} & hyperspectral radiance & 3: $610\times340\times103$;\; 5: $10\times61\times10\times34\times103$\\
Salinas~\cite{noauthor_hyperspectral_nodate} & hyperspectral radiance & 6: $16\times32\times6\times32\times6\times32$\\
The Well, radiative layer~\cite{ohana_well_2024} & density, velocity & 4: $3\times21\times32\times96$;\; 5: $3\times21\times32\times96\times2$\\
The Well, gravity and cooling~\cite{ohana_well_2024} & density, velocity & 8: $2^4\times3\times16^3$\\
The Well, viscoelastic~\cite{ohana_well_2024} & conformation fields & 3: $8\times64^2$\\
GyroSwin / GKW~\cite{paischer_gyroswin_2025} & gyrokinetic distribution & 6: $2\times16\times4\times8\times32\times16$;\; $2\times32\times8\times16\times85\times32$\\
Fusion Equilibrium Challenge~\cite{michoski_fusion_2026} & DIII-D / MAST equilibria & 3: $36$--$168\times65^2$\\
SNS Beam Test Facility~\cite{hoover_five-dimensional_2023} & 5D phase-space density & 5: $23\times30\times23\times22\times18$;\; $35\times44\times35\times33\times27$\\
Wind-farm wind tunnel~\cite{bossuyt_wind_2018} & velocity histograms & 8--20: $2^{8}$, $2^{12}$, $2^{16}$, $2^{20}$\\
MILD ignition~\cite{frascino_dns_2025} & combustion histograms & 12--20: $2^{12}$, $2^{16}$, $2^{20}$\\
UCI SPECT Heart~\cite{cios_spect_2001} & diagnostic histograms & 12, 16, 20: $2^{12}$, $2^{16}$, $2^{20}$\\
UCI gas sensor drift~\cite{vergara_gas_2012} & sensor histograms & 8--16: $2^{8}$, $2^{12}$, $2^{16}$\\
PySCF~\cite{sun_recent_2020} & two-electron integrals & 4: $n^4$, $n\in\{6,7,8,9,13,15,17\}$\\
\bottomrule
\end{tabular}
\end{table}

\begin{table}[htbp]
\centering\setlength{\tabcolsep}{4pt}
\caption{Generated physical families.}\label{tab:gen-sources}
\begin{tabular}{@{}>{\raggedright\arraybackslash}p{128pt}>{\raggedright\arraybackslash}p{92pt}>{\raggedright\arraybackslash}p{133pt}@{}}
\toprule
Family & Quantity & Tensors ($d$: mode sizes)\\
\midrule
Free kinetic transport & phase-space density & 8: $2\times3\times7^6$\\
Parametric kinetic transport & density under uncertainty & 12, 16: modes of size 2 and 3\\
Branched heat conduction & temperature histograms & 16, 20: $2^{16}$, $2^{20}$\\
Screened diffusion & concentration histograms & 16, 20: $2^{16}$, $2^{20}$\\
Ginzburg--Landau ($\varphi^4$) & equilibrium configurations & 6--12; out-of-distribution 14\\
Transverse-field Ising, Heisenberg & ground-state amplitudes & 10--15: $2^{10}$ to $2^{15}$\\
Classical Ising on a grid & Boltzmann weights & 12, 16, 20: $2^{12}$, $2^{16}$, $2^{20}$\\
Spin glasses & Boltzmann weights & 12, 16, 20: $2^{12}$, $2^{16}$, $2^{20}$\\
Random Ry/CZ circuits & state amplitudes & 12, 16, 20: $2^{12}$, $2^{16}$, $2^{20}$\\
Parametric diffusion & solution histograms & 12, 16, 20: $2^{12}$, $2^{16}$, $2^{20}$\\
\bottomrule
\end{tabular}
\end{table}

\section{Tightness of the lower bound}\label{app:certificates}\label{app:tight}
These results support \cref{rem:gap}. Topologies are taken in
$\mathcal T_d$, which does not change $C_\varepsilon^\star$ and
$S_\varepsilon^\star$ (\cref{lem:laminar}). For a tolerance $t>0$, $r_A(t)$
is the smallest rank $r$ with $\tau_A(r)\le t\|\mathcal X\|_F$, as in
\cref{subsec:certificates}; it is nonincreasing in $t$. An admissible
topology $G=(V,E)$ has at most $2d-3$ edges, and each of its vertices has at
most $d$ neighbors. Indeed, every branch at a vertex contains a leaf, hence a
mode. Moreover, if $G$ has an edge and $V_1$ is the set of its vertices that
carry a mode, the other vertices have at least three neighbors, so
$2|E|\ge3|V\setminus V_1|+|V_1|$. With $|E|=|V|-1$ and $|V_1|\le d$, this
gives $|E|\le2|V_1|-3\le2d-3$.

Let $(G_L,\mathbf r_L)$ attain $L_\varepsilon^{\rm all}$, with $b\ge1$
edges, and let
\[
\kappa_\varepsilon:=\max_{e\in E(G_L)}
\frac{r_{A_e}(\varepsilon/\sqrt b)}{r_{A_e}(\varepsilon)}
\]
be the growth of the ranks of its edges when the tolerance is divided by
$\sqrt b$.

\begin{corollary}\label{cor:kappa}
$S_\varepsilon(G_L)\le\kappa_\varepsilon^{d}L_\varepsilon^{\rm all}$. In
particular, if $\kappa_\varepsilon=1$, then
$L_\varepsilon^{\rm all}=C_\varepsilon^\star=S_\varepsilon^\star$.
\end{corollary}

\begin{proof}
Give each edge $e$ of $G_L$ the rank
$r'_e:=r_{A_e}(\varepsilon/\sqrt b)$. Then
$\tau_{A_e}(r'_e)^2\le\varepsilon^2\|\mathcal X\|_F^2/b$ for each of the $b$
edges, so $\mathbf r'$ satisfies the constraint of~\eqref{eq:certificate},
and $S_\varepsilon(G_L)\le\mathrm{stor}(G_L,\mathbf r')$. The bond of
$e$ separates $A_e$, so the constraint of this cut gives
$r_{L,e}\ge\Gamma_{G_L}(A_e;\mathbf r_L)\ge r_{A_e}(\varepsilon)$, and
$r'_e\le\kappa_\varepsilon\,r_{L,e}$. A vertex has at most $d$ incident
edges, so each term of~\eqref{eq:stor} is multiplied by at most
$\kappa_\varepsilon^{d}$ when $\mathbf r_L$ is replaced by $\mathbf r'$, and
$\mathrm{stor}(G_L,\mathbf r')\le\kappa_\varepsilon^{d}
L_\varepsilon^{\rm all}$. If $\kappa_\varepsilon=1$, then
$S_\varepsilon^\star\le S_\varepsilon(G_L)\le L_\varepsilon^{\rm all}\le
C_\varepsilon^\star\le S_\varepsilon^\star$ by \cref{thm:certificate}.
\end{proof}

The growth $\kappa_\varepsilon$ is small when the spectra are products of
geometric sequences.

\begin{lemma}[Geometric spectra]\label{lem:geometric}
Let $m\ge1$, $q\in(0,1)^m$, and
$\mu_k:=\prod_{i=1}^m(1-q_i)q_i^{k_i}$ for $k\in\mathbb N^m$. Let $h(r)$ be
the sum of all the $\mu_k$ except the $r$ largest, and
$a(t):=\min\{r\ge1:h(r)\le t^2\}$. For every $\beta\ge1$, there exist $c_1$
and $t_0>0$, depending only on $q$ and $\beta$, such that
\[
a(t/\beta)\le\Bigl(1+\frac{c_1}{\log(1/t)}\Bigr)\,a(t)
\qquad\text{for }0<t\le t_0 .
\]
If $m=1$, then $a(t/\beta)\le a(t)+\lceil2\log\beta/\log(1/q_1)\rceil$ for
$0<t<1$.
\end{lemma}

\begin{proof}
If $m=1$, then $h(r)=q_1^r$, so
$a(t)=\lceil2\log(1/t)/\log(1/q_1)\rceil$ for $t<1$, which gives the last
claim. In general, let $\ell_i:=\log(1/q_i)$, $|\ell|:=\sum_i\ell_i$, and
$\lambda(k):=\langle k,\ell\rangle$, so that $\mu_k=\mu_0e^{-\lambda(k)}$.
For $s\ge0$, let $N(s)$ be the number of indices $k$ with $\lambda(k)\le s$,
and $T(s)$ the sum of the other $\mu_k$, so that $h(N(s))=T(s)$.

The unit cubes $k+[0,1)^m$ with $\lambda(k)\le s$ cover the simplex
$\{x\ge0:\langle x,\ell\rangle\le s\}$ and lie in the simplex
$\{x\ge0:\langle x,\ell\rangle\le s+|\ell|\}$, so, with
$v:=m!\prod_i\ell_i$,
\begin{equation}\label{eq:count}
s^m/v\le N(s)\le(s+|\ell|)^m/v .
\end{equation}
Next, let $j\ge1$ and $u:=j\max_i\ell_i$. An index $k$ with
$\lambda(k)>s+u$ has $k_1+\dots+k_m>j$. Removing $j$ units from its first
nonzero coordinates gives an index $k'$ with $\lambda(k')>s$ and
$\mu_k\le(\max_iq_i)^j\mu_{k'}$, and at most $\binom{j+m-1}{m-1}$ indices
$k$ give the same $k'$. Hence
$T(s+u)\le\binom{j+m-1}{m-1}(\max_iq_i)^j\,T(s)$. This factor tends to zero
as $j\to\infty$, and we fix $j$, depending only on $q$ and $\beta$, such
that
\begin{equation}\label{eq:shift}
T(s+u)\le T(s)/\beta^2\qquad\text{for every }s\ge0 .
\end{equation}
Now let $s(t):=\inf\{s\ge0:T(s)\le t^2\}$. Since $T$ is nonincreasing and
right-continuous, $T(s(t))\le t^2<T(s)$ for $s<s(t)$, so $a(t)>N(s)$ for
$s<s(t)$, and \cref{eq:count} gives $a(t)\ge s(t)^m/v$. By \cref{eq:shift},
$h(N(s(t)+u))=T(s(t)+u)\le(t/\beta)^2$, so
$a(t/\beta)\le N(s(t)+u)\le(s(t)+u+|\ell|)^m/v$. Therefore
$a(t/\beta)/a(t)\le\bigl(1+(u+|\ell|)/s(t)\bigr)^m$. Finally, some index $k$
has $s(t)<\lambda(k)\le s(t)+\ell_1$, so
$t^2\ge T(s(t))\ge\mu_0q_1e^{-s(t)}$, and $s(t)\ge\log(1/t)$ for
$t\le\mu_0q_1$. The claim follows from $(1+x)^m\le1+(2^m-1)x$ for
$x\in[0,1]$, with $x=(u+|\ell|)/\log(1/t)$, which is at most one for $t$
small.
\end{proof}

Gaussian functions have such spectra. Let $Q\in\mathbb R^{d\times d}$ be
symmetric positive definite, and let $F(x)=c_Q\exp(-\tfrac12x^\top Qx)$,
with $c_Q$ such that $\|F\|_{L^2(\mathbb R^d)}=1$; it is the square root
of the centered normal density of covariance $(2Q)^{-1}$.
By~\cite[Sect.~3.2.1]{manabe_state_2025}, the squared Schmidt coefficients
of $F$ across a cut $A$ are the numbers $\mu_k$ of \cref{lem:geometric}, for
some $m\le\min(|A|,|A^c|)$ and $q\in(0,1)^m$ that depend only on $Q$ and
$A$: a linear change of variables on each side of the cut factorizes $F$
into $m$ functions of two correlated variables, one on each side, and
functions of one side only, and each pair has a geometric spectrum by
Mehler's formula~\cite{mehler_ueber_1866}. If $m=0$, $F$ has
rank one across $A$. A tensor $\mathcal X$ with $\|\mathcal X\|_F=1$
discretizes $F$ through isometries $J_k:\mathbb R^{n_k}\to L^2(\mathbb R)$,
for instance the piecewise constant interpolation on a grid. We write
$J:=J_1\otimes\dots\otimes J_d$.

\begin{proposition}[Gaussian functions]\label{prop:gaussian}
Let $\theta\in[0,1)$. There exist $c_2$ and $\varepsilon_0>0$, depending only
on $Q$, $d$, and $\theta$, such that, for every $\varepsilon\le\varepsilon_0$
and every discretization with
$\|J\mathcal X-F\|_{L^2}\le\theta\varepsilon/\sqrt{2d-3}$,
\[
1\le\frac{C_\varepsilon^\star}{L_\varepsilon^{\rm all}}\le
\frac{S_\varepsilon^\star}{L_\varepsilon^{\rm all}}\le
1+\frac{c_2}{\log(1/\varepsilon)} .
\]
\end{proposition}

\begin{proof}
For $H\in L^2(\mathbb R^d)$ and a cut $A$, let $\tau_A^H(r)$ be the tail of
the Schmidt coefficients of $H$ across $A$, that is, the distance from $H$
to the functions of rank at most $r$ across $A$, and let
$r_A^H(t):=\min\{r\ge1:\tau_A^H(r)\le t\|H\|_{L^2}\}$. Since the $J_k$ are
isometries, $J\mathcal X$ has the singular values of
$\mathcal X^{\langle A\rangle}$ across $A$, and $\tau_A^H(r)$ is
$1$-Lipschitz in $H$. With $\delta:=\theta\varepsilon/\sqrt{2d-3}$, this
gives $|\tau_A(r)-\tau_A^F(r)|\le\delta$ for all $r$, and
\begin{equation}\label{eq:discretization}
r_A^F(t+\delta)\le r_A(t)\le r_A^F(t-\delta)\qquad\text{for }t>\delta .
\end{equation}
Let $(G_L,\mathbf r_L)$ attain $L_\varepsilon^{\rm all}$, with $b$ edges. If
$b=0$, then $G_L$ is the dense topology, whose storage is at least
$S_\varepsilon^\star$, and
$L_\varepsilon^{\rm all}=C_\varepsilon^\star=S_\varepsilon^\star$ by
\cref{thm:certificate}. Otherwise,
$b\le2d-3$. Since $r_A$ and $r_A^F$ are nonincreasing and
$\delta\le\theta\varepsilon$, \cref{eq:discretization} gives, for every edge
$e$ of $G_L$,
\[
\frac{r_{A_e}(\varepsilon/\sqrt b)}{r_{A_e}(\varepsilon)}\le
\frac{r_{A_e}^F\bigl((1-\theta)\varepsilon/\sqrt{2d-3}\bigr)}
{r_{A_e}^F\bigl((1+\theta)\varepsilon\bigr)} .
\]
If $F$ has rank one across $A_e$, the right-hand side is one. Otherwise,
$r_{A_e}^F$ is the function $a$ of \cref{lem:geometric}, which bounds the
right-hand side by $1+c_1/\log(1/t)$, with $t=(1+\theta)\varepsilon$ and
$\beta=\sqrt{2d-3}\,(1+\theta)/(1-\theta)$. Taking the largest constant over
the finitely many cuts, $\kappa_\varepsilon\le1+c_3/\log(1/\varepsilon)$ for
$\varepsilon$ small, and \cref{cor:kappa} gives
$S_\varepsilon^\star/L_\varepsilon^{\rm all}\le
S_\varepsilon(G_L)/L_\varepsilon^{\rm all}\le\kappa_\varepsilon^{d}\le
1+c_2/\log(1/\varepsilon)$. The first two inequalities of the statement are
\cref{thm:certificate}.
\end{proof}

\section{Proof of \texorpdfstring{\crefnp{thm:query-lb}}{the query lower bound}}\label{app:query-lb}
We follow the outline of \cref{subsec:query-lb}, with $d=2m$ (odd orders
are treated at the end) and $\Delta:=1-\varepsilon^2$. The spectrum of a
tensor of norm one across a cut $A$ is \emph{flat} of rank $R$ if its
matricization has $R$ nonzero singular values, all equal; then
$\tau_A(r)^2=1-r/R$ for $r\le R$, so that $r_A(\varepsilon)\ge\Delta R$.

\paragraph{The family}
Let $q$ be a prime with $m^2<q<2m^2$~\cite[Thm.~418]{hardy_introduction_1979},
so that the modes, of size $q$, are indexed by $\mathbb F_q$, and let
$g(x):=(x-1)\cdots(x-m)$. Let
\[
\mathcal X_0:=q^{-m/2}\sum_{p}e_{p(1)}\otimes\cdots\otimes e_{p(d)},
\]
where $p$ runs over the $q^m$ polynomials $r+c\,g$ over $\mathbb F_q$ with
$\deg r\le m-2$ and $c\in\mathbb F_q$, and $(e_a)_{a\in\mathbb F_q}$ is the
canonical basis of $\mathbb R^q$. The tensor $\mathcal X_A$ is obtained
from $\mathcal X_0$ by permuting the modes so that $A_0:=\{1,\dots,m\}$ is
sent onto $A$, and $p|_B$ is the list of the values of $p$ on the modes of
$B$.

\begin{lemma}[Roots~{\cite[Lemma~14]{beelen_twisted_2022}}]\label{lem:qlb-roots}
A nonzero polynomial $p=r+c\,g$ vanishes on a set $S$ of $m$ modes only if
$S=A_0$.
\end{lemma}

\begin{proof}
If $c=0$, then $\deg p\le m-2$. Otherwise, $p=c\prod_{k\in S}(x-k)$, and the
coefficients of $x^{m-1}$ give $\sum_{k\in S}k=1+\dots+m$ modulo $q$. The
difference of these integers lies in $[0,m^2]$ and $m^2<q$, so it is zero,
and $S=A_0$.
\end{proof}

\begin{lemma}[Indistinguishability]\label{lem:qlb-flat}
Let $B$ be a set of at most $m$ modes, other than $A$ and $A^c$. Across
$B$, the spectrum of $\mathcal X_A$ is flat, of rank $q^{|B|}$. Since
$A^c\notin\mathcal C_d$, this gives property~\textup{(i)}.
\end{lemma}

\begin{proof}
Permuting the modes, we may assume $A=A_0$. Grouping the terms by their
part $\pi:=p|_B$ on $B$,
\[
\mathcal X_0^{\langle B\rangle}=q^{-m/2}\sum_{\pi}e_\pi\otimes v_\pi,
\qquad v_\pi:=\sum_{p\,:\,p|_B=\pi}e_{p|_{B^c}} .
\]
Distinct polynomials have distinct completions $p|_{B^c}$: their
difference, of degree at most $m$, cannot vanish on $B^c$, which has more
than $m$ modes, or $m$ modes other than $A_0$ (\cref{lem:qlb-roots}). The
$v_\pi$ are thus orthogonal, and this is a singular value decomposition.
As $p\mapsto p|_B$ is linear, all the parts are taken equally often, so
the spectrum is flat, and its rank is the number of parts, $q^{|B|}$: on
$m$ modes other than $A_0$ that contain $B$, the $q^m$ polynomials take
distinct values (\cref{lem:qlb-roots}), hence all the possible ones.
\end{proof}

\begin{lemma}[Storage gap]\label{lem:qlb-gap}
For $\mathcal X_A$, some topology that contains $A$ has
$S_\varepsilon\le2q^{d-1}$, and every topology that does not contain $A$
has $C_\varepsilon\ge\Delta^3q^d$. Since $\Delta^3q>0.97\,d^2/4>2\alpha$
and $C_\varepsilon\le S_\varepsilon$ (\cref{prop:bounds}), this gives
property~\textup{(ii)} for both objectives.
\end{lemma}

\begin{proof}
On $A$, $p$ takes the values of $r$, hence at most $q^{m-1}$ lists, so
two cores that carry $A$ and $A^c$, joined by a bond of dimension
$q^{m-1}$, represent $\mathcal X_A$ with $2q^{d-1}$ entries. Conversely,
let $G$ not contain $A$, and $\mathcal Y\in\mathrm{TN}(G,\mathbf r)$ be
within $\varepsilon$ of $\mathcal X_A$. Walking towards any branch (a
component of $G$ without the current vertex) with more than $m$ modes ends
at a vertex $v$ whose branches have at most $m$ modes. These are sides of
cuts of edges, hence neither $A$ nor $A^c$. Merge the branches into groups
as long as the modes of two groups form a set of at most $m$ modes other
than $A$ and $A^c$. At most three groups remain: otherwise, if
$D_1,\dots,D_4$ are the modes of the four smallest, $D_1\cup D_2$ and
$D_1\cup D_3$ have at most $m$ modes, so $D_1\cup D_2$ is $A$ or $A^c$, and
$D_1\cup D_3$, which meets both, is neither: $D_1$ and $D_3$ could still be
merged. The bonds that join a group,
with modes $D$, to $v$ separate $D$, so by \cref{lem:capacity}, the
Eckart--Young theorem, and \cref{lem:qlb-flat}, the product $\varrho_D$ of
their dimensions satisfies $\varrho_D\ge r_D(\varepsilon)\ge\Delta
q^{|D|}$. If $v$ carries $a$ modes, its core has
$q^a\prod_D\varrho_D\ge\Delta^3q^{d}$ entries.
\end{proof}

\begin{proof}[Proof of \crefnp{thm:query-lb}]
Answer each query $B$ with the flat spectrum of rank $q^{|B|}$. For every
balanced cut $A$ that is not queried, these are the spectra of
$\mathcal X_A$, by~(i). A deterministic algorithm that computes at most
$Q$ spectra thus returns the same topology on all these tensors; by~(ii),
it contains all these cuts, and a tree contains at most one balanced cut
(see the proof of \cref{lem:laminar}), so $\nu-Q\le1$. Averaging over its
random choices, a randomized algorithm that succeeds with probability at
least $1/2$ on each tensor satisfies $\nu/2\le Q+1$. Finally, $\binom{2m}{m}\ge4^m/(2\sqrt m)$ gives
$\nu\ge\sqrt2\,2^{d-2}/\sqrt d$, hence the two bounds.
\end{proof}

\paragraph{Odd orders}
For $d=2m+1$, a last mode with a fixed unit vector is added. Across $B$,
the spectrum is that of $\mathcal X_A$ across $B\cap[2m]$, so each tensor
has two hidden cuts, and hidden cuts of different tensors cross. The proof
applies with the modes of $[2m]$ in place of $[d]$, with $3q^{2m-1}$ in
place of $2q^{d-1}$, as $\Delta^3q>0.97\,(49/256)\,d^2>3\alpha$, and with
$\nu=\frac12\binom{2m}{m}\ge\sqrt2\,2^{d-3}/\sqrt d$.

\section{Proof of \texorpdfstring{\crefnp{thm:known-spectra}}{the hardness theorem with known spectra}}\label{app:known-spectra}
Let $H$ be a graph on the modes $[d]$ with degrees two or three, whose
edges we call \emph{links}, $q\ge2$, and $\Delta:=1-\varepsilon^2$. Each
link $\{i,j\}$ carries $\phi:=q^{-1/2}\sum_{s=1}^qe_s\otimes e_s$, with one
index of size $q$ at $i$ and one at $j$; $\mathcal X_H$ is the product of
these vectors, and mode $i$ groups its indices, so $n_i=q^{\deg(i)}$.
Across a cut $A$, a link inside one side gives a factor of rank one, and a
link across $A$ gives $q^{-1/2}$ times the identity of size $q$: the
spectrum is flat, of rank $q^{c_H(A)}$, where $c_H(A)$ counts the links
across $A$. On a topology $G$, the
\emph{path} of a link $\{i,j\}$ joins the vertices that carry $i$ and $j$,
the \emph{load} $\ell_v(G)$ of a vertex $v$ is the number of paths through
$v$, and $W(G):=\sum_vq^{2\ell_v(G)}$.

\begin{lemma}[Storage]\label{lem:ks-storage}
For every tree topology $G$,
$\Delta^2\,W(G)\le C_\varepsilon(G)\le S_\varepsilon(G)\le W(G)$.
\end{lemma}

\begin{proof}
With the bond dimensions $q^{c_H(A_e)}$, the tails are zero, and each bond
has one index of size $q$ per link routed through it. In each of its two
directions from $v$, the path of a link through $v$ ends at a mode of $v$
or leaves by an edge, so the core of $v$ has $q^{2\ell_v(G)}$ entries. The
middle inequality is \cref{prop:bounds}.

For the lower bound, let $\mathcal Y\in\mathrm{TN}(G,\mathbf r)$ be within
$\varepsilon$ of $\mathcal X_H$, and $v$ a vertex, with modes $B_0$, and
branches (components of $G$ without $v$) with modes $B_1,\dots,B_k$ and
bonds of dimensions $r_1,\dots,r_k$. Let $\Pi_j$ project onto the span of
the $r_j$ tensors given by the $j$th branch, $\Pi_0:=I$, and
$\Pi:=\bigotimes_j\Pi_j$. Then $\Pi\mathcal Y=\mathcal Y$, so
$\varepsilon^2\ge\|\mathcal X_H-\Pi\mathcal X_H\|^2
=1-\langle\mathcal X_H,\Pi\mathcal X_H\rangle$. Let $E'$ be the links with
ends in two different sets $B_j$, $a$ the number of them with an end in
$B_0$, and $m_0$ the number of links inside $B_0$, so that
$\ell_v(G)=|E'|+m_0$. Contracting $\Pi_j$ on both sides with the vectors
$\phi$ of the links inside $B_j$ gives a matrix $T_j$, indexed by the
values of the links of $E'$ at $B_j$, with eigenvalues in $[0,1]$ and rank
at most $r_j$, so $\|T_j\|_F^2\le r_j$; and $T_0=I$, of size $q^a$. Then
$\langle\mathcal X_H,\Pi\mathcal X_H\rangle=q^{-|E'|}\sum_{s,t}\prod_j
T_j[s_j,t_j]\le q^{-|E'|}q^{a/2}\prod_{j\ge1}\sqrt{r_j}$, since each index $(s_f,t_f)$ belongs to two arrays $T_j$, so the
contraction is a sequence of matrix products, and $\|MN\|_F\le
\|M\|_F\|N\|_F$. Hence
$r_1\cdots r_k\ge\Delta^2q^{2|E'|-a}$, and the core of $v$ has
$q^{a+2m_0}r_1\cdots r_k\ge\Delta^2q^{2\ell_v(G)}$ entries.
\end{proof}

\begin{lemma}[Loads~\cite{harvey_treewidth_2018,bodlaender_treewidth_2025}]\label{lem:ks-loads}
The smallest value of $\max_v\ell_v(G)$ over the topologies $G$ is
$\mathrm{tw}(L(H))+1$, where $L(H)$ is the line graph of $H$; it is
attained by an admissible topology, and is NP-hard to compute when $H$ is a
cubic graph with each edge subdivided once.
\end{lemma}

\begin{proof}
The sets of links routed through the vertices of a topology form a tree
decomposition of $L(H)$, since two links that share a mode pass through the
vertex that carries it, so $\mathrm{tw}(L(H))\le\max_v\ell_v(G)-1$.
Conversely,~\cite[Thm.~2.4]{harvey_treewidth_2018} gives a tree, with the
modes on distinct leaves, whose vertices lie on at most
$\mathrm{tw}(L(H))+1$ paths; removing the vertices without modes that have
at most two neighbors, and joining their neighbors, gives an admissible
topology (\cref{def:admissible}) with the same loads. Finally, the line
graphs of these graphs $H$ are the cubic line graphs
of~\cite[Sect.~5.3]{bodlaender_treewidth_2025}, whose treewidth is NP-hard
to compute~\cite[Cor.~19]{bodlaender_treewidth_2025}.
\end{proof}

\begin{proof}[Proof of \crefnp{thm:known-spectra}]
Take the graphs $H$ of \cref{lem:ks-loads} and
$q:=\lfloor\sqrt{2\alpha d}/\Delta\rfloor+1$, so that
$\Delta^2q^2>2\alpha d$. The modes have size at most $q^3=O(d^{3/2})$,
$\mathcal X_H$ is described by $H$, and its spectra are given by counting
links, which is~\textup{(i)}. For~\textup{(ii)}, let
$w:=\mathrm{tw}(L(H))+1$, and let $\widehat G$ be within a factor $\alpha$
of the optimum, for $S_\varepsilon$ or $C_\varepsilon$. Some admissible
topology $G^\star$ has its loads at most $w$ (\cref{lem:ks-loads}) and at
most $2d-2$ vertices (\cref{app:certificates}), so by \cref{lem:ks-storage},
$\Delta^2q^{2\max_v\ell_v(\widehat G)}\le\alpha W(G^\star)\le2\alpha d\,
q^{2w}<\Delta^2q^{2w+2}$. The largest load of $\widehat G$, computed in
polynomial time, is thus $w$, and computing $\widehat G$ gives
$\mathrm{tw}(L(H))$.
\end{proof}

\section{Rank allocation, construction, and rounding}\label{app:evaluation}
This appendix outlines the numerical steps of \cref{sec:evaluation}. The
rank allocation scores every evaluated family $\mathcal F$. The
construction and the rounding then build a network on the topology
$G:=G_{\mathcal F}=(V,E)$ of the best families. The spectra of the cuts
$A_e$, $e\in E$, are read from the spectral cache~\eqref{eq:cache}.

\subsection{Rank allocation}
The allocation seeks bond dimensions $\mathbf r$ that
solve~\eqref{eq:certificate}: minimize $\mathrm{stor}(G,\mathbf r)$ subject
to $\sum_{e\in E}\tau_{A_e}(r_e)^2\le\varepsilon^2\|\mathcal X\|_F^2$. The
storage~\eqref{eq:stor} is a sum of products of bond dimensions, so the
cost of one more unit of rank on an edge $e=\{u,v\}$,
\[
c_e(\mathbf r)=\sum_{w\in\{u,v\}}\Bigl(\prod_{k\in P(w)}n_k\Bigr)
\prod_{f\in\delta(w)\setminus\{e\}}r_f ,
\]
depends on the other bond dimensions. We combine two methods and keep the
cheaper of the two allocations. Both satisfy the constraint.
\begin{enumerate}
\item \emph{Marginal costs.} Given $\mathbf r$, we compute the costs
$c_e(\mathbf r)$ and keep, on each edge $e$, the singular values with
$\sigma_{A_e,j}^2\ge\lambda\,c_e(\mathbf r)$, and at least one. The
threshold $\lambda$ is adjusted by bisection so that the constraint holds.
We then update the costs and repeat a few times. This keeps the singular
values that carry the most energy per stored entry. A final local search
changes one rank at a time, and accepts a change only if it lowers the
storage and keeps the constraint.
\item \emph{Exhaustive search.} When the number of candidate rank vectors
is small (at most $3\cdot10^4$), we enumerate them: all the integer ranks
for small bond dimensions, and a logarithmic grid that contains the small
ranks for the others. Partial rank vectors that cannot satisfy the
constraint are discarded.
\end{enumerate}
The exhaustive search is exact on its grid, but the allocation is not
guaranteed to be optimal over all integer ranks. It thus returns an upper
bound $\widehat S_\varepsilon(G)\ge S_\varepsilon(G)$, with equality when
the exhaustive search covers all the integer ranks. The
reward~\eqref{eq:payoff} uses $\widehat S_\varepsilon$.

\subsection{Construction}
The network $\mathcal Y_0\in\mathrm{TN}(G,\mathbf r)$ is built by
successive splits, as in the hierarchical
SVD~\cite{grasedyck_hierarchical_2010}. We start from a single core that
holds $\mathcal X$. For each cut $A$ of $\mathcal F$:
\begin{enumerate}
\item find the core that $A$ splits, and orthogonalize the other cores
towards it by QR factorizations;
\item matricize this core along $A$, and truncate its SVD at the allocated
rank;
\item replace the core by the two factors, joined by a new bond.
\end{enumerate}
The QR factorizations do not change the tensor. They bring the network to
an orthogonal form in which the singular values of the core along $A$ are
those of the whole network across $A$.

The cuts are processed in order of increasing size, so that each cut is
split after the cuts it contains. Each truncation then acts on one side of
every later cut, the truncation errors are orthogonal, and
$\|\mathcal X-\mathcal Y_0\|_F^2\le\sum_{A\in\mathcal F}\tau_A(r_A)^2$, the
bound of \cref{prop:bounds}.

\subsection{Rounding and error control}
The constraint of~\eqref{eq:certificate} is conservative, so the relative
error $e_0:=\|\mathcal X-\mathcal Y_0\|_F/\|\mathcal X\|_F$ is often
smaller than $\varepsilon$. Rounding uses this slack to lower the ranks
further. It works on the spectra of $\mathcal Y_0$, which differ from those
of $\mathcal X$, and follows the TT rounding
of~\cite{oseledets_tensor-train_2011} on the tree, in two passes.
\begin{enumerate}
\item \emph{Allocation.} We bring the network to orthogonal form around
each bond, compute the local spectra, and run the marginal-cost allocation
on them, with a tolerance $\varepsilon_{\rm r}$ in place of
$\varepsilon$, to propose smaller ranks.
\item \emph{Truncation.} We visit the bonds. At each bond, we
reorthogonalize the network, recompute the local SVD, truncate it at the
proposed rank, or at a larger one if the tolerance would be exceeded, and
absorb the factors into the two neighboring cores.
\end{enumerate}
We first take $\varepsilon_{\rm r}=(\max\{0,\varepsilon^2-e_0^2\})^{1/2}$.
This choice is justified only when the errors of the two stages are
orthogonal, so we compute the rounded network $\mathcal Y$ and check
$\|\mathcal X-\mathcal Y\|_F\le\varepsilon\|\mathcal X\|_F$ directly. If the
check fails, we round again with the more cautious tolerance
$\varepsilon_{\rm r}=\max\{0,\varepsilon-e_0\}$, and check again. A network
that fails the check is discarded.
Finally, two neighboring cores are merged when their contraction lowers the
storage. This step is exact, and the error is checked again. The reported
storage is that of the final cores.

\end{document}

%% file: ex_shared.tex
\usepackage{lipsum}
\usepackage{amsfonts}
\usepackage{amssymb}
\usepackage{booktabs}
\usepackage{mathrsfs}
\usepackage{mathtools}
\usepackage{graphicx}
\usepackage{epstopdf}
\usepackage{tikz}
\usetikzlibrary{arrows.meta}
\usepackage{xcolor}
\usepackage{algorithmic}
\ifpdf
  \DeclareGraphicsExtensions{.eps,.pdf,.png,.jpg}
\else
  \DeclareGraphicsExtensions{.eps}
\fi

\newsiamremark{remark}{Remark}
\crefname{remark}{Remark}{Remarks}
\AddToHook{env/remark/begin}{\crefalias{theorem}{remark}}
\newsiamremark{hypothesis}{Hypothesis}
\crefname{hypothesis}{Hypothesis}{Hypotheses}
\newsiamthm{claim}{Claim}
\newsiamremark{fact}{Fact}
\crefname{fact}{Fact}{Facts}

\headers{TenParse: Structure Search for Tree Tensor Networks}{Zakaria Baba, Houman Owhadi}

\title{TenParse: Learning-Guided Structure Search for Tree Tensor Networks}

\author{Zakaria Baba\thanks{Applied and Computational Mathematics, California Institute of Technology, Pasadena, CA
  (\email{zbaba@caltech.edu}).}
\and Houman Owhadi\thanks{Computing and Mathematical Sciences, California Institute of Technology, Pasadena, CA
  (\email{owhadi@caltech.edu}).}
}

\usepackage{amsopn}

%% file: figures/cuts.tex
\begin{figure}[tbhp]
\centering
\definecolor{cS}{HTML}{8E3B91}\definecolor{cN}{HTML}{0072B2}%
\definecolor{cC}{HTML}{009E73}\definecolor{cE}{HTML}{D55E00}%
\tikzset{
  lab/.style={font=\footnotesize, inner sep=1pt},
  ttl/.style={font=\small, inner sep=1pt, anchor=base},
  fml/.style={font=\footnotesize, inner sep=1pt, anchor=base},
  tn/.style={circle, draw=black!70, fill=black!6, line width=0.6pt,
             minimum size=0.46cm, inner sep=0pt, font=\footnotesize},
  leg/.style={line width=1.1pt, black!70},
  bond/.style={line width=1.7pt, cS},
  new/.style={line width=1.9pt, cE},
  blab/.style={font=\scriptsize, inner sep=1pt, above},
  stp/.style={-{Stealth[length=5pt]}, line width=0.8pt, black!40},
  region/.style={fill=cE, fill opacity=0.18, draw=cE, draw opacity=0.6, line width=0.5pt}}
\newcommand{\Leg}[3]{\draw[leg] (#1) -- ++(#2,-0.55) node[below, lab] {$i_{#3}$};}
\newcommand{\nw}[1]{\textcolor{cE}{#1}}

\begin{tikzpicture}
\def\yA{0}
\node[ttl] at (1.05,0.75) {(a) dense tensor};
\node[tn] (X) at (1.05,\yA) {$\mathcal X$};
\Leg{X}{-0.60}{1}\Leg{X}{-0.20}{2}\Leg{X}{0.20}{3}\Leg{X}{0.60}{4}
\filldraw[region] plot[smooth cycle, tension=0.6] coordinates {(1.10,0.28) (0.75,0.18) (0.32,-0.50) (0.34,-0.87) (0.98,-0.87) (1.07,-0.40) (1.12,0.00)};
\node[fml] at (1.05,-1.25) {$\mathcal X_{i_1i_2i_3i_4}$};

\draw[stp] (2.00,\yA) -- (2.75,\yA);

\node[ttl] at (4.35,0.75) {(b) cut $\{1,2\}$};
\node[tn] (A) at (3.65,\yA) {$A$};
\node[tn] (B) at (5.05,\yA) {$B$};
\draw[new] (A) -- (B) node[midway, blab, text=cE] {$a$};
\Leg{A}{-0.20}{1}\Leg{A}{0.20}{2}\Leg{B}{-0.20}{3}\Leg{B}{0.20}{4}
\filldraw[region] plot[smooth cycle, tension=0.6] coordinates {(3.62,0.28) (3.36,0.18) (3.20,-0.35) (3.24,-0.87) (3.62,-0.87) (3.66,-0.40) (3.68,0.00)};
\node[fml] at (4.35,-1.25)
  {$\mathcal X_{i_1i_2i_3i_4}\approx\sum_{\nw{a}}A_{i_1i_2\nw{a}}\,B_{\nw{a}i_3i_4}$};

\draw[stp] (6.40,\yA) -- (7.05,\yA);

\node[ttl] at (9.70,0.75) {(c) cut $\{1\}$};
\node[tn] (C) at (8.35,\yA) {$C$};
\node[tn] (D) at (9.70,\yA) {$D$};
\node[tn] (B) at (11.05,\yA) {$B$};
\draw[new]  (C) -- (D) node[midway, blab, text=cE] {$b$};
\draw[bond] (D) -- (B) node[midway, blab, text=cS] {$a$};
\Leg{C}{0}{1}\Leg{D}{0}{2}\Leg{B}{-0.20}{3}\Leg{B}{0.20}{4}
\filldraw[region] plot[smooth cycle, tension=0.6] coordinates {(11.08,0.28) (11.34,0.18) (11.50,-0.35) (11.46,-0.87) (11.08,-0.87) (11.04,-0.40) (11.02,0.00)};
\node[fml] at (9.70,-1.25)
  {$\mathcal X_{i_1i_2i_3i_4}\approx\sum_{a,\nw{b}}C_{i_1\nw{b}}\,D_{\nw{b}i_2a}\,B_{a\,i_3i_4}$};

\end{tikzpicture}

\vspace{4mm}

\begin{tikzpicture}
\def\yB{-2.85}
\node[ttl] at (3.10,\yB+0.75) {(d) cut $\{4\}$: a tensor train};
\node[tn] (C) at (1.15,\yB) {$C$};
\node[tn] (D) at (2.45,\yB) {$D$};
\node[tn] (E) at (3.75,\yB) {$E$};
\node[tn] (F) at (5.05,\yB) {$F$};
\draw[bond] (C) -- (D) node[midway, blab, text=cS] {$b$};
\draw[bond] (D) -- (E) node[midway, blab, text=cS] {$a$};
\draw[new]  (E) -- (F) node[midway, blab, text=cE] {$c$};
\Leg{C}{0}{1}\Leg{D}{0}{2}\Leg{E}{0}{3}\Leg{F}{0}{4}
\filldraw[region] plot[smooth cycle, tension=0.6] coordinates {(2.12,\yB-0.09) (2.45,\yB-0.05) (2.78,\yB-0.09) (2.74,\yB-0.60) (2.64,\yB-0.90) (2.26,\yB-0.90) (2.16,\yB-0.60)};
\node[fml] at (3.10,\yB-1.45)
  {$\mathcal X_{i_1i_2i_3i_4}\approx\sum_{a,b,\nw{c}}C_{i_1b}\,D_{b\,i_2a}\,E_{a\,i_3\nw{c}}\,F_{\nw{c}i_4}$};

\draw[stp] (6.30,\yB) -- (6.90,\yB);

\node[ttl] at (9.45,\yB+0.75) {(e) cut $\{2\}$: a tree};
\node[tn] (G) at (8.75,\yB+0.15) {$G$};
\node[tn] (C) at (7.75,\yB-0.40) {$C$};
\node[tn] (H) at (8.75,\yB-0.55) {$H$};
\node[tn] (E) at (9.85,\yB-0.40) {$E$};
\node[tn] (F) at (11.05,\yB-0.40) {$F$};
\draw[bond] (C) -- (G) node[midway, blab, above left, text=cS] {$b$};
\draw[new]  (H) -- (G) node[pos=0.45, right, font=\scriptsize, inner sep=1.5pt, text=cE] {$e$};
\draw[bond] (G) -- (E) node[midway, blab, above right, text=cS] {$a$};
\draw[bond] (E) -- (F) node[midway, blab, text=cS] {$c$};
\draw[leg] (C) -- ++(0,-0.40) node[below, lab] {$i_1$};
\draw[leg] (H) -- ++(0,-0.25) node[below, lab] {$i_2$};
\draw[leg] (E) -- ++(0,-0.40) node[below, lab] {$i_3$};
\draw[leg] (F) -- ++(0,-0.40) node[below, lab] {$i_4$};
\node[fml] at (9.45,\yB-1.45)
  {$\mathcal X_{i_1i_2i_3i_4}\approx\sum_{a,b,c,\nw{e}}C_{i_1b}\,H_{i_2\nw{e}}\,G_{b\nw{e}a}\,E_{a\,i_3c}\,F_{c\,i_4}$};
\end{tikzpicture}
\caption{A sequence of cuts applied to a dense order-$4$ tensor, in
graphical notation: a vertex is a tensor, a leg an index, and a bond a
summation index. In each network, the orange curve marks the next cut,
which becomes the highlighted bond of the following network; the
corresponding decomposition is written below each network.}
\label{fig:cuts}
\end{figure}

%% file: fig_topologies.tex
\begin{figure}[tbhp]
\centering
\definecolor{cS}{HTML}{8E3B91}\definecolor{cN}{HTML}{0072B2}%
\definecolor{cC}{HTML}{009E73}\definecolor{cE}{HTML}{D55E00}%
\tikzset{
  lab/.style={font=\footnotesize, inner sep=1pt},
  ttl/.style={font=\small, inner sep=1pt, anchor=base},
  tn/.style={circle, draw=black!70, fill=black!6, line width=0.6pt,
             minimum size=0.50cm, inner sep=0pt, font=\footnotesize},
  leg/.style={line width=1.1pt, black!70},
  bond/.style={line width=1.7pt, cS},
  blab/.style={font=\scriptsize, inner sep=1pt, text=cS}}
\begin{tikzpicture}
\node[ttl] at (0.80,1.55) {(a) dense};
\node[tn] (X) at (0.80,0.20) {$\mathcal X$};
\foreach \a/\k in {-0.60/1,-0.20/2,0.20/3,0.60/4}
  \draw[leg] (X) -- ++(\a,-0.55) node[below, lab] {$i_{\k}$};

\node[ttl] at (4.10,1.55) {(b) tensor train};
\foreach \k/\x in {1/2.45,2/3.55,3/4.65,4/5.75}{
  \node[tn, minimum size=0.66cm, font=\scriptsize] (g\k) at (\x,0.20)
    {$\mathcal G^{(\k)}$};
  \draw[leg] (g\k) -- ++(0,-0.45) node[below, lab] {$i_{\k}$};}
\foreach \k/\l in {1/2,2/3,3/4}
  \draw[bond] (g\k) -- node[above, blab] {$\alpha_{\k}$} (g\l);

\node[ttl] at (7.85,1.55) {(c) binary tree};
\node[tn] (cl) at (7.25,0.95) {$C_L$};
\node[tn] (cr) at (8.45,0.95) {$C_R$};
\foreach \k/\x in {1/6.75,2/7.55,3/8.15,4/8.95}{
  \node[tn] (u\k) at (\x,0.20) {$U_{\k}$};
  \draw[leg] (u\k) -- ++(0,-0.45) node[below, lab] {$i_{\k}$};}
\draw[bond] (cl) -- node[above, blab] {$\beta$} (cr);
\draw[bond] (cl) -- node[left,  blab] {$\alpha_1$} (u1);
\draw[bond] (cl) -- node[right, blab] {$\alpha_2$} (u2);
\draw[bond] (cr) -- node[left,  blab] {$\alpha_3$} (u3);
\draw[bond] (cr) -- node[right, blab] {$\alpha_4$} (u4);

\node[ttl] at (11.25,1.55) {(d) Tucker};
\node[tn] (s) at (11.25,0.95) {$S$};
\foreach \k/\x in {1/10.35,2/10.95,3/11.55,4/12.15}{
  \node[tn] (t\k) at (\x,0.20) {$U_{\k}$};
  \draw[bond] (s) -- (t\k);
  \draw[leg] (t\k) -- ++(0,-0.45) node[below, lab] {$i_{\k}$};}
\end{tikzpicture}
\caption{Four widely used tree topologies for an order-four tensor.}
\label{fig:topologies}
\end{figure}

%% file: fig_summary_of_notations.tex
\begin{figure}[tbhp]
\centering
\definecolor{cS}{HTML}{8E3B91}\definecolor{cN}{HTML}{0072B2}%
\definecolor{cC}{HTML}{009E73}\definecolor{cE}{HTML}{D55E00}%
\tikzset{
  lab/.style={font=\footnotesize, inner sep=1pt},
  ttl/.style={font=\small, inner sep=1pt, anchor=base west},
  tn/.style={circle, draw=black!70, fill=black!6, line width=0.6pt,
             minimum size=0.50cm, inner sep=0pt, font=\scriptsize},
  leg/.style={line width=1.1pt, black!70},
  bond/.style={line width=1.7pt, cS},
  blab/.style={font=\scriptsize, inner sep=1pt, text=cS},
  region/.style={fill=cE, fill opacity=0.15, draw=cE, draw opacity=0.6,
                 line width=0.5pt},
  setl/.style={font=\scriptsize, text=black!60, inner sep=1.5pt, anchor=east}}
\begin{tikzpicture}
\node[ttl] at (0.10,1.05) {(a) topology $G_{\mathcal F}$};
\filldraw[region] plot[smooth cycle, tension=0.55] coordinates
  {(1.25,-0.62) (0.25,-1.50) (-0.12,-2.55) (0.95,-2.82) (2.60,-2.76)
   (2.66,-1.75) (1.80,-0.70)};
\node[tn] (v0) at (2.40, 0.00) {$v_0$};
\node[tn] (v1) at (1.30,-1.00) {$v_1$};
\node[tn] (v2) at (0.50,-2.00) {$v_2$};
\node[tn] (v3) at (2.15,-2.00) {$v_3$};
\node[tn] (v4) at (3.50,-1.00) {$v_4$};
\node[tn] (v5) at (3.95,-2.00) {$v_5$};
\node[setl] at (v0.west) {$[6]$};
\node[setl] at (v1.west) {$\{1,2,3\}$};
\node[setl] at (v2.west) {$\{1\}$};
\node[setl] at (v3.west) {$\{2,3\}$};
\node[setl] at (v4.west) {$\{5,6\}$};
\node[setl] at (v5.west) {$\{6\}$};
\draw[bond, cE] (v0) -- node[above left, blab, text=cE] {$r_{123}$} (v1);
\draw[bond] (v1) -- node[left,  blab] {$r_{1}$}  (v2);
\draw[bond] (v1) -- node[right, blab] {$r_{23}$} (v3);
\draw[bond] (v0) -- node[above right, blab] {$r_{56}$} (v4);
\draw[bond] (v4) -- node[right, blab] {$r_{6}$}  (v5);
\draw[leg] (v0) -- ++(0.55,0.35)   node[right, lab] {$i_4$};
\draw[leg] (v2) -- ++(0,-0.45)     node[below, lab] {$i_1$};
\draw[leg] (v3) -- ++(-0.18,-0.45) node[below, lab] {$i_2$};
\draw[leg] (v3) -- ++(0.18,-0.45)  node[below, lab] {$i_3$};
\draw[leg] (v4) -- ++(-0.40,-0.40) node[below, lab] {$i_5$};
\draw[leg] (v5) -- ++(0,-0.45)     node[below, lab] {$i_6$};
\node[lab, text=cE] at (1.25,-3.10) {$A=\{1,2,3\}$};

\node[ttl] at (4.62,1.05) {(b) tensor network notation (\Cref{sec:ttn})};
\node[anchor=north west, inner sep=0pt, font=\footnotesize] at (4.62,0.60) {%
\renewcommand{\arraystretch}{1.12}%
\begin{tabular}{@{}c c c c c@{}}
\hline
$v$ & set & $P(v)$ & $\delta(v)$ & $C(v)$\\
\hline
$v_0$ & $[6]$       & $\{4\}$     & $e_{123},\,e_{56}$ & $v_1,\,v_4$\\
$v_1$ & $\{1,2,3\}$ & $\emptyset$ & $e_{123},\,e_{1},\,e_{23}$ & $v_2,\,v_3$\\
$v_2$ & $\{1\}$     & $\{1\}$     & $e_{1}$ & $\emptyset$\\
$v_3$ & $\{2,3\}$   & $\{2,3\}$   & $e_{23}$ & $\emptyset$\\
$v_4$ & $\{5,6\}$   & $\{5\}$     & $e_{56},\,e_{6}$ & $v_5$\\
$v_5$ & $\{6\}$     & $\{6\}$     & $e_{6}$ & $\emptyset$\\
\hline
\noalign{\vskip 3pt}
\multicolumn{5}{@{}l@{}}{\rule{0pt}{3.4ex}%
$\begin{aligned}
\mathrm{stor}(G_{\mathcal F},\mathbf r)
  &= n_4\,r_{123}r_{56}+r_{123}r_{1}r_{23}+n_1r_{1}\\
  &\quad+n_2n_3\,r_{23}+n_5\,r_{56}r_{6}+n_6r_{6}
\end{aligned}$}\\[2pt]
\hline
\end{tabular}};

\node[ttl] at (0.00,-3.75) {(c) cut and bond (\Cref{sec:tnss})};
\node[anchor=north west, inner sep=0pt, font=\footnotesize, text width=4.3cm,
      align=left] at (0.00,-4.00)
  {The edge $e_{123}$ induces the cut $A\mid A^c$, with $A=\{1,2,3\}$,
   and carries the bond dimension $r_{123}$.};

\node[ttl] at (4.62,-3.75) {(d) laminar family (\Cref{sec:laminar})};
\node[anchor=north west, inner sep=0pt, font=\footnotesize] at (4.62,-4.00)
  {$\mathcal F=\bigl\{\{1\},\{6\},\{2,3\},\{5,6\},\{1,2,3\}\bigr\}$.};
\end{tikzpicture}
\caption{The notation of \Cref{sec:ttn,sec:tnss,sec:laminar} on an example.}
\label{fig:summary_of_notations}
\end{figure}

%% file: fig_ht6.tex
\begin{figure}[tbhp]
\centering
\definecolor{cS}{HTML}{8E3B91}\definecolor{cE}{HTML}{D55E00}%
\tikzset{
  lab/.style={font=\footnotesize, inner sep=1pt},
  ttl/.style={font=\small, inner sep=1pt, anchor=base},
  tn/.style={circle, draw=black!70, fill=black!6, line width=0.6pt,
             minimum size=0.40cm, inner sep=0pt},
  bad/.style={circle, draw=cE, fill=cE!15, line width=0.9pt,
             minimum size=0.40cm, inner sep=0pt},
  leg/.style={line width=1.1pt, black!70},
  bond/.style={line width=1.6pt, cS},
  dup/.style={line width=1.6pt, cE},
  setl/.style={font=\scriptsize, text=black!55, inner sep=1.5pt},
  blab/.style={font=\scriptsize, inner sep=1pt, text=cS}}
\newcommand{\HtLeg}[2]{\draw[leg] (#1) -- ++(0,-0.40) node[below, lab] {$i_{#2}$};}
\begin{tikzpicture}
\node[ttl] at (2.55,2.65) {(a) HT dimension tree};
\node[bad] (r)   at (2.55,2.10) {};
\node[tn]  (a1)  at (1.25,1.40) {};
\node[tn]  (a2)  at (3.85,1.40) {};
\node[tn]  (l1)  at (0.65,0.70) {};
\node[tn]  (a23) at (1.85,0.70) {};
\node[tn]  (l4)  at (3.25,0.70) {};
\node[tn]  (a56) at (4.45,0.70) {};
\node[tn]  (l2)  at (1.50,0.00) {};
\node[tn]  (l3)  at (2.20,0.00) {};
\node[tn]  (l5)  at (4.10,0.00) {};
\node[tn]  (l6)  at (4.80,0.00) {};
\draw[dup]  (r) -- (a1);  \draw[dup]  (r) -- (a2);
\draw[bond] (a1) -- (l1); \draw[bond] (a1) -- (a23);
\draw[bond] (a23) -- (l2); \draw[bond] (a23) -- (l3);
\draw[bond] (a2) -- (l4); \draw[bond] (a2) -- (a56);
\draw[bond] (a56) -- (l5); \draw[bond] (a56) -- (l6);
\HtLeg{l1}{1}\HtLeg{l2}{2}\HtLeg{l3}{3}\HtLeg{l4}{4}\HtLeg{l5}{5}\HtLeg{l6}{6}
\node[setl, anchor=west] at (r.east)   {$[6]$};
\node[setl, anchor=east] at (a1.west)  {$\{1,2,3\}$};
\node[setl, anchor=west] at (a2.east)  {$\{4,5,6\}$};
\node[setl, anchor=west] at (a23.east) {$\{2,3\}$};
\node[setl, anchor=west] at (a56.east) {$\{5,6\}$};

\node[ttl] at (8.55,2.65) {(b) admissible, $G_{\mathcal F}$};
\node[tn] (b1)  at (7.25,1.40) {};
\node[tn] (b2)  at (9.85,1.40) {};
\node[tn] (m1)  at (6.65,0.70) {};
\node[tn] (b23) at (7.85,0.70) {};
\node[tn] (m4)  at (9.25,0.70) {};
\node[tn] (b56) at (10.45,0.70) {};
\node[tn] (m2)  at (7.50,0.00) {};
\node[tn] (m3)  at (8.20,0.00) {};
\node[tn] (m5)  at (10.10,0.00) {};
\node[tn] (m6)  at (10.80,0.00) {};
\draw[bond] (b1) -- node[above, blab] {$r_{123}$} (b2);
\draw[bond] (b1) -- (m1); \draw[bond] (b1) -- (b23);
\draw[bond] (b23) -- (m2); \draw[bond] (b23) -- (m3);
\draw[bond] (b2) -- (m4); \draw[bond] (b2) -- (b56);
\draw[bond] (b56) -- (m5); \draw[bond] (b56) -- (m6);
\HtLeg{m1}{1}\HtLeg{m2}{2}\HtLeg{m3}{3}\HtLeg{m4}{4}\HtLeg{m5}{5}\HtLeg{m6}{6}
\node[setl, anchor=east] at (b1.west)  {$\{1,2,3\}$};
\node[setl, anchor=west] at (b2.east)  {$[6]$};
\node[setl, anchor=west] at (b23.east) {$\{2,3\}$};
\node[setl, anchor=west] at (b56.east) {$\{5,6\}$};
\end{tikzpicture}
\caption{(a)~Hierarchical Tucker dimension tree for $d=6$, with a redundant
root (orange). (b)~The admissible topology obtained by absorbing it.}
\label{fig:ht6}
\end{figure}

%% file: fig_capacity.tex
\begin{figure}[tbhp]
\centering
\definecolor{cP}{HTML}{8E3B91}%
\definecolor{cO}{HTML}{D55E00}%
\begin{tikzpicture}[
  vx/.style={circle, draw=black, fill=black!8, line width=0.5pt,
             minimum size=6.2mm, inner sep=0pt, font=\scriptsize},
  leg/.style={draw=black, line width=0.5pt},
  bond/.style={draw=cP, line width=1.3pt},
  sbond/.style={draw=cO, line width=1.3pt},
  sleg/.style={draw=cO, line width=1.1pt},
  bl/.style={font=\scriptsize, text=cP, inner sep=1pt},
  sl/.style={font=\scriptsize, text=cO, inner sep=1pt},
  il/.style={font=\scriptsize, inner sep=1pt},
  blob/.style={draw=cO!70, fill=cO!18, line width=0.4pt, rounded corners=4pt},
]
\newcommand{\cross}[1]{%
  \draw[cO, line width=1pt] ($(#1)+(-0.08,-0.08)$) -- ($(#1)+(0.08,0.08)$);
  \draw[cO, line width=1pt] ($(#1)+(-0.08,0.08)$) -- ($(#1)+(0.08,-0.08)$);}
\newcommand{\ttrain}[4]{%
  \foreach \k/\x in {1/0,2/1.3,3/2.6,4/3.9} \coordinate (g\k) at (\x,0);
  \draw[blob] (-0.26,-0.3) rectangle (0.26,-1.02);
  \draw[blob] (2.34,-0.3) rectangle (2.86,-1.02);
  \ifnum#1=1 \draw[sbond] (g1)--(g2) node[sl,midway,above=1pt]{$\alpha_1$};
  \else \draw[bond] (g1)--(g2) node[bl,midway,above]{$\alpha_1$}; \fi
  \ifnum#2=1 \draw[sbond] (g2)--(g3) node[sl,midway,above=1pt]{$\alpha_2$};
  \else \draw[bond] (g2)--(g3) node[bl,midway,above]{$\alpha_2$}; \fi
  \ifnum#3=1 \draw[sbond] (g3)--(g4) node[sl,midway,above=1pt]{$\alpha_3$};
  \else \draw[bond] (g3)--(g4) node[bl,midway,above]{$\alpha_3$}; \fi
  \draw[leg] (g1)--++(0,-0.62) node[il,below]{$i_1$};
  \draw[leg] (g2)--++(0,-0.62) node[il,below]{$i_2$};
  \ifnum#4=1 \draw[sleg] (g3)--++(0,-0.62) node[il,below]{$i_3$};
  \else \draw[leg] (g3)--++(0,-0.62) node[il,below]{$i_3$}; \fi
  \draw[leg] (g4)--++(0,-0.62) node[il,below]{$i_4$};
  \foreach \k in {1,2,3,4} \node[vx] at (g\k) {$\mathcal G^{(\k)}$};
  \ifnum#1=1 \cross{$(g1)!0.5!(g2)$} \fi
  \ifnum#2=1 \cross{$(g2)!0.5!(g3)$} \fi
  \ifnum#3=1 \cross{$(g3)!0.5!(g4)$} \fi
  \ifnum#4=1 \cross{$(g3)+(0,-0.42)$} \fi}
\begin{scope}
  \node[font=\small] at (1.95,0.85) {(a) $S=\{\alpha_1,i_3\}$, $N_S=r_1n_3$};
  \ttrain{1}{0}{0}{1}
\end{scope}
\begin{scope}[xshift=5.6cm]
  \node[font=\small] at (1.95,0.85) {(b) $S=\{\alpha_1,\alpha_2,\alpha_3\}$, $N_S=r_1r_2r_3$};
  \ttrain{1}{1}{1}{0}
\end{scope}
\end{tikzpicture}

\caption{In \Crefnp{fig:capacity}(a), the bond $\alpha_1$ and the physical index
$i_3$ separate the cut $\{1,3\}$, with $N_S=r_1n_3$. In (b), the three bonds
separate it, with $N_S=r_1r_2r_3$. Other sets also do, such as $\{i_2,\alpha_3\}$
with $N_S=n_2r_3$, and $\Gamma_G(\{1,3\};\mathbf r)$ is the smallest $N_S$
over all of them.}

\label{fig:capacity}
\end{figure}

%% file: fig_tenparse_overview.tex
\begin{figure}[tbhp]
\centering
\definecolor{cS}{HTML}{8E3B91}%
\definecolor{cE}{HTML}{D55E00}%
\definecolor{cN}{HTML}{0072B2}%
\definecolor{cC}{HTML}{009E73}%
\newcommand{\nb}[1]{\tikz[baseline=(nbc.base)]\node[circle, fill=black!70,
  text=white, inner sep=0.7pt, minimum size=9pt, font=\tiny\bfseries] (nbc) {#1};}%
\newcommand{\mnet}[3]{%
  \begin{scope}[shift={#1}]
    \foreach \c [count=\i] in {#2} {\xdef\mnetn{\i}}%
    \ifnum\mnetn>1
      \foreach \i in {2,...,\mnetn} {%
        \pgfmathsetmacro{\xa}{(\i-2)*0.25-(\mnetn-1)*0.125}%
        \pgfmathsetmacro{\xb}{(\i-1)*0.25-(\mnetn-1)*0.125}%
        \pgfmathtruncatemacro{\bi}{\i-1}%
        \ifnum\bi=#3 \draw[mnew] (\xa,0) -- (\xb,0);
        \else \draw[mbond] (\xa,0) -- (\xb,0); \fi}%
    \fi
    \foreach \c [count=\i] in {#2} {%
      \pgfmathsetmacro{\xx}{(\i-1)*0.25-(\mnetn-1)*0.125}%
      \ifcase\c
      \or \draw[mleg] (\xx,0) -- ++(-90:0.17);
      \or \draw[mleg] (\xx,0) -- ++(-115:0.18); \draw[mleg] (\xx,0) -- ++(-65:0.18);
      \or \draw[mleg] (\xx,0) -- ++(-132:0.18); \draw[mleg] (\xx,0) -- ++(-90:0.17);
          \draw[mleg] (\xx,0) -- ++(-48:0.18);
      \or \draw[mleg] (\xx,0) -- ++(-148:0.19); \draw[mleg] (\xx,0) -- ++(-111:0.18);
          \draw[mleg] (\xx,0) -- ++(-69:0.18); \draw[mleg] (\xx,0) -- ++(-32:0.19);
      \fi
      \node[mtn] at (\xx,0) {};}%
  \end{scope}}
\newcommand{\spec}[3]{%
  \begin{scope}[shift={#1}]
    \edef\speclist{#3}%
    \foreach \h [count=\i] in \speclist
      \fill[#2] ({(\i-1)*0.09},0) rectangle ++(0.065,\h);
    \draw[black!40, line width=0.3pt] (-0.03,0) -- (0.46,0);
  \end{scope}}
\begin{tikzpicture}[
  font=\scriptsize,
  pnl/.style={rounded corners=4pt, line width=0.5pt, draw=black!25},
  ttl/.style={font=\footnotesize, anchor=base west, inner sep=0pt},
  ref/.style={font=\scriptsize, text=black!50, anchor=base west, inner sep=0pt},
  sub/.style={font=\scriptsize, text=black!55, anchor=base west, inner sep=0pt},
  box/.style={draw=black!40, fill=white, rounded corners=2pt, line width=0.5pt,
              align=center, inner sep=2pt},
  snode/.style={draw=black!35, fill=white, rounded corners=2pt, line width=0.5pt,
                minimum width=1.2cm, minimum height=0.78cm, inner sep=0pt},
  thin/.style={-{Stealth[length=1.8mm,width=1.3mm]}, line width=0.7pt, draw=black!45},
  loop/.style={-{Stealth[length=2.4mm,width=1.8mm]}, line width=1.3pt, rounded corners=4pt},
  lab/.style={text=black!75, inner sep=1pt},
  mtn/.style={circle, draw=black!70, fill=black!6, line width=0.4pt,
              minimum size=0.16cm, inner sep=0pt},
  mleg/.style={draw=black!70, line width=0.6pt},
  mbond/.style={draw=cS, line width=1.0pt},
  mnew/.style={draw=cE, line width=1.1pt},
  tok/.style={draw=cN!70, fill=cN!12, line width=0.5pt, inner sep=0pt,
              minimum height=0.34cm, font=\tiny},
]
\useasboundingbox (0,0.5) rectangle (13,13.1);

\draw[pnl, fill=black!3] (0,11.45) rectangle (13,13.1);
\node[ttl] (tO) at (0.2,12.8) {Offline training};
\node[ref] at ($(tO.base east)+(0.2,0)$) {\S\ref{sec:offline}};
\draw[draw=black!40, fill=white, rounded corners=2pt, line width=0.5pt] (0.25,11.55) rectangle (6.95,12.6);
\node[lab, anchor=west, text=black] at (0.33,12.45) {training data};
\node[box, minimum width=3.0cm, minimum height=0.55cm] (dp) at (1.95,11.93)
  {exact optima, $d\le5$\\[-1pt] by dynamic programming};
\node[box, minimum width=3.0cm, minimum height=0.55cm] (sp) at (5.2,11.93)
  {self-play, $d>5$\\[-1pt] from the online search};
\node[box, minimum width=2.9cm, minimum height=0.6cm] (upd) at (9.6,12.08)
  {train the network\\[-1pt] minimize $\mathcal{L}$ in \eqref{eq:loss}};
\draw[thin] (6.95,12.08) -- (upd.west);

\draw[pnl] (0,0.55) rectangle (13,11.0);
\node[ttl] (tI) at (0.2,10.72) {Online search};
\node[ref] at ($(tI.base east)+(0.2,0)$) {once per tensor $\mathcal{X}$};
\draw[pnl] (0.15,4.75) rectangle (6.3,10.5);
\draw[pnl] (6.7,4.75) rectangle (12.85,10.5);
\draw[pnl] (0.15,0.7) rectangle (6.3,4.0);
\draw[pnl] (6.7,0.7) rectangle (12.85,4.0);

\node[ttl] (tA) at (0.3,10.2) {(a) tree search};
\node[ref] at ($(tA.base east)+(0.15,0)$) {\S\ref{sec:search}};
\node[sub] at (0.3,9.87) {MCTS with the policy network as prior};
\node[snode] (r0) at (3.6,9.15) {};
\node[snode, draw=black!75, line width=0.9pt] (n1) at (1.6,7.95) {};
\node[snode] (n2) at (4.25,7.95) {};
\node[snode] (n3) at (5.6,7.95) {};
\node[snode, draw=cE, line width=0.9pt, dash pattern=on 2pt off 1pt] (n4) at (1.6,6.75) {};
\node[snode] (n5) at (4.25,6.75) {};
\node[snode, draw=black!75, line width=0.9pt, fill=black!4] (tt) at (1.6,5.3) {};
\draw[black!30, line width=0.5pt] (r0.south) -- (n2.north);
\draw[black!30, line width=0.5pt] (r0.south) -- (n3.north);
\draw[black!30, line width=0.5pt] (n1.south) -- (n5.north);
\draw[black!75, line width=1pt] (r0.south) -- (n1.north);
\draw[cE, line width=1pt] (n1.south) -- (n4.north);
\draw[black!60, line width=0.9pt, dash pattern=on 2pt off 1.2pt] (n4.south) -- (tt.north);
\mnet{(3.6,9.28)}{4}{0}        \node[lab] at (3.6,8.9)  {$\emptyset$};
\mnet{(1.6,8.08)}{1,3}{1}      \node[lab] at (1.6,7.7)  {$+\{1\}$};
\mnet{(4.25,8.08)}{2,2}{1}     \node[lab] at (4.25,7.7) {$+\{1,2\}$};
\mnet{(5.6,8.08)}{3,1}{1}      \node[lab] at (5.6,7.7)  {$+\{3\}$};
\mnet{(1.6,6.88)}{1,2,1}{2}    \node[lab] at (1.6,6.5)  {$+\{4\}$};
\mnet{(4.25,6.88)}{1,1,2}{2}   \node[lab] at (4.25,6.5) {$+\{1,3\}$};
\mnet{(1.6,5.43)}{1,1,1,1}{2}  \node[lab] at (1.6,5.05) {$\mathcal{F}$};
\node[lab, anchor=west, align=left] at (2.3,7.95) {descend\\[-1pt] with $\pi_\theta$};
\node[lab, anchor=west, align=left, text=cE] at (2.3,6.75) {expand\\[-1pt] a new cut};
\node[lab, anchor=west] at (1.75,6.02) {$+\{1,2\}$, STOP};
\draw[black!55, line width=0.7pt, -{Stealth[length=1.6mm,width=1.2mm]}, rounded corners=3pt]
  (tt.west) -- (0.55,5.3) -- (0.55,9.15) -- (r0.west);
\node[lab, rotate=90] at (0.38,7.2) {back up the best score};

\node[ttl] (tB) at (6.85,10.2) {(b) policy--value network};
\node[ref] at ($(tB.base east)+(0.15,0)$) {\S\ref{sec:network}};
\node[tok, minimum width=0.45cm, rounded corners=2pt] (k1) at (7.1,5.95) {$\{1\}$};
\node[tok, minimum width=0.45cm, rounded corners=2pt] (k2) at (7.62,5.95) {$\{4\}$};
\node[tok, minimum width=0.66cm, rounded corners=2pt, draw=cN!45, fill=white,
      dash pattern=on 1.5pt off 1pt] (k3) at (8.5,5.95) {$\{1,3\}$};
\foreach \k [count=\i] in {1,2,3,4}
  \node[tok, circle, minimum size=0.34cm, fill=cN!25] at (8.98+\i*0.42,5.95) {$\k$};
\node[tok, minimum width=0.34cm, fill=black!12, draw=black!45] (kg) at (11.5,5.95) {};
\node[lab] at (7.36,6.32) {cuts of $\mathcal{F}_s$};
\node[lab] at (8.5,6.32) {cached};
\node[lab] at (10.03,6.32) {modes};
\node[lab] at (11.5,6.32) {global};
\draw[cC!70, line width=0.5pt] (6.88,5.72) -- (6.88,5.65) -- (8.83,5.65) -- (8.83,5.72);
\node[box, draw=cN!70, fill=cN!10, minimum width=5.9cm, minimum height=0.75cm]
  (enc) at (9.8,7.2)
  {transformer encoder\\[-1pt]{\color{black!60}attention follows the tree structure of $\mathcal{F}_s$}};
\foreach \x in {7.36,8.5,10.03,11.5} \draw[thin, draw=cN!60] (\x,6.48) -- (\x,6.81);
\foreach \x/\t [count=\i] in {7.525/vertex, 9.045/{spectral\\[-1pt] correction},
                               10.565/STOP, 12.085/value} {
  \node[box, draw=cN!70, minimum width=1.35cm, minimum height=0.65cm] (h\i) at (\x,8.4) {\t};
  \draw[thin, draw=cN!60] (\x,7.58) -- (\x,8.06);}
\node[lab, text=black!55] at (9.805,7.82) {four heads};
\draw[cN!60, line width=0.5pt] (6.85,8.78) -- (6.85,8.85) -- (11.24,8.85) -- (11.24,8.78);
\node[lab, text=black] (pi) at (9.045,9.1) {$\pi_\theta$: next cut or STOP};
\node[lab, text=black] (vv) at (12.085,9.1) {$v_\theta$};

\node[ttl] (tC) at (1.85,3.7) {(c) numerical evaluation};
\node[ref] at ($(tC.base east)+(0.15,0)$) {\S\ref{sec:evaluation}};
\node[box, minimum width=1.0cm, minimum height=1.0cm] (F) at (1.6,1.75) {};
\mnet{(1.6,1.9)}{1,1,1,1}{2}
\node[lab] at (1.6,1.48) {$\mathcal{F}$};
\node[box, minimum width=3.6cm, minimum height=0.72cm] (svd) at (4.15,1.75) {};
\spec{(2.55,1.54)}{cE!85}{0.32,0.2,0.1,0.05,0.02}
\node[lab, text=black, anchor=west, align=left] at (3.2,1.75)
  {1.\ SVD of $\mathcal{X}_A$\\[-1pt] for each new cut $A$};
\node[box, minimum width=3.6cm, minimum height=0.72cm] (Fr) at (4.15,2.85) {};
\mnet{(2.8,2.85)}{1,1,1,1}{0}
\foreach \x/\r in {-0.25/2, 0/4, 0.25/3}
  \node[font=\tiny, text=black!80, inner sep=0pt] at (2.8+\x,3.03) {$\r$};
\node[lab, text=black, anchor=west, align=left] at (3.35,2.85)
  {2.\ allocate the ranks\\[-1pt] $\to$ score $\rho(\mathcal{F})$};
\draw[thin] (F) -- (svd);
\draw[thin] (svd) -- (Fr);

\node[ttl] (tD) at (6.85,3.7) {(d) spectral cache};
\node[ref] at ($(tD.base east)+(0.15,0)$) {\S\ref{sec:evaluation}};
\node[sub] at (6.85,3.37) {cache $\mathcal{Q}_m$ of all spectra computed so far};
\draw[draw=cE, fill=cE!8, rounded corners=2pt, line width=0.8pt] (6.9,1.85) rectangle ++(0.82,0.72);
\spec{(6.98,1.95)}{cE!85}{0.32,0.2,0.1,0.05,0.02}
\node[lab, anchor=north east, font=\tiny] at (7.7,2.55) {$\{1,2\}$};
\foreach \lbl/\x/\hs in {
    {$\{1\}$}/7.82/{0.45,0.12,0.05,0.02,0.01},
    {$\{2\}$}/8.74/{0.4,0.2,0.08,0.03,0.01},
    {$\{3\}$}/9.66/{0.43,0.14,0.06,0.03,0.01},
    {$\{4\}$}/10.58/{0.38,0.22,0.1,0.04,0.02},
    {$\{1,3\}$}/11.5/{0.36,0.25,0.15,0.09,0.05}} {
  \draw[draw=cC!50, fill=white, rounded corners=2pt, line width=0.4pt]
    (\x,1.85) rectangle ++(0.82,0.72);
  \spec{(\x+0.08,1.95)}{cC!75}{\hs}
  \node[lab, anchor=north east, font=\tiny] at (\x+0.8,2.55) {\lbl};
}

\draw[black!70, line width=0.5pt] (pi.north) -- (9.045,9.65);
\draw[loop, draw=black!70] (vv.north) |- (6.3,9.65);
\node[lab, anchor=south west] at (6.85,9.67) {\nb{1}\ guide the search};
\draw[loop, draw=black!70] (tt.south) -- (F.north);
\node[lab, anchor=west, align=left] at (1.75,4.38)
  {\nb{2}\ only for promising topologies};
\draw[thin, draw=black!70, rounded corners=3pt] (Fr.east) -- (6.12,2.85) |- (tt.east);
\node[lab, anchor=south, text=cE] at (3.95,5.32) {spectral score $\rho(\mathcal{F})$};
\draw[loop, draw=black!70] (svd.south) |- (7.31,0.95) -- (7.31,1.83);
\node[lab, anchor=south west, text=cE] at (4.35,0.97) {\nb{3}\ new spectra};
\draw[loop, draw=black!70] (7.85,4.0) -- (7.85,5.63);
\node[lab, anchor=west] at (7.95,4.38) {\nb{4}\ selected cached spectra};
\draw[thin, line width=0.8pt] (5.2,11.0) -- (sp.south);
\node[lab, anchor=east] at (5.12,11.24) {search results $\pi^+$, $\rho$};
\draw[thin, line width=0.8pt, rounded corners=3pt] (upd.east) -| (12.2,10.5);
\node[lab, anchor=west] at (12.27,11.24) {$\theta$};

\end{tikzpicture}
\caption{Overview of \textsc{TenParse} (here $d=4$).}
\label{fig:overview}
\end{figure}

%% file: figures/policy.tex
\begin{figure}[tbhp]
\centering
\definecolor{cB}{HTML}{0072B2}
\definecolor{cO}{HTML}{D55E00}
\definecolor{cG}{HTML}{009E73}
\begin{tikzpicture}[
  core/.style={circle, fill=black!85, inner sep=0pt, minimum size=5.5pt},
  leg/.style={draw=black!55, dash pattern=on 1.3pt off 1pt, line width=0.5pt},
  bond/.style={draw=black!80, line width=0.9pt},
  ml/.style={font=\scriptsize, text=black!75, inner sep=0.8pt},
  ttl/.style={font=\sffamily\footnotesize, anchor=west, inner sep=0pt},
  num/.style={circle, inner sep=0pt, minimum size=11pt,
              font=\sffamily\bfseries\scriptsize, text=white},
  inp/.style={font=\sffamily\scriptsize, text=black!55},
  arr/.style={-{Stealth[length=2mm,width=1.6mm]}, draw=black!50, line width=0.8pt},
  tag/.style={font=\scriptsize, anchor=west, inner sep=1pt},
]
\draw[rounded corners=5pt, draw=cB!55, line width=0.6pt] (0,0) rectangle (3.0,4.2);
\draw[rounded corners=5pt, draw=cO!55, line width=0.6pt] (3.35,0) rectangle (6.55,4.2);
\draw[rounded corners=5pt, draw=cG!55, line width=0.6pt] (6.9,0) rectangle (9.9,4.2);
\draw[rounded corners=5pt, draw=black!30, line width=0.6pt] (10.25,0) rectangle (12.9,4.2);
\foreach \x in {3.04,6.59,9.94} \draw[arr] (\x,2.1) -- ++(0.27,0);

\node[num, fill=cB] at (0.3,3.88) {1};
\node[ttl] at (0.58,3.88) {Choose a vertex $v$};
\coordinate (R) at (0.85,3.1); \coordinate (B) at (1.35,2.4); \coordinate (C) at (1.85,1.7);
\draw[bond] (R) -- (B) -- (C);
\foreach \a/\k in {-178/4,-148/5,-118/6} \draw[leg] (R) -- ++(\a:0.55) node[ml, anchor=\a+180] {\k};
\foreach \a/\k in {-150/2,-118/3} \draw[leg] (B) -- ++(\a:0.5) node[ml, anchor=\a+180] {\k};
\draw[leg] (C) -- ++(-120:0.45) node[ml, anchor=60] {1};
\node[core] at (R) {}; \node[core] at (B) {}; \node[core] at (C) {};
\draw[cB, line width=1.1pt] (B) circle (0.17);
\node[tag, text=cB!65] at ($(R)+(0.17,0.06)$) {$0.35$};
\node[tag, text=cB] at ($(B)+(0.22,0.06)$) {$\mathbf{0.65}$};
\node[tag, text=cB, font=\scriptsize] at ($(B)+(0.22,-0.22)$) {$v$};
\node[inp] at (1.5,0.25) {input: $h_v$};

\node[num, fill=cO] at (3.65,3.88) {2};
\node[ttl] at (3.93,3.88) {Split $v$};
\node[font=\scriptsize, text=black!60] at (4.95,3.42) {$C(v)\cup P(v)$};
\foreach \x/\sel in {4.1/1,4.95/1,5.8/0} {
  \ifnum\sel=1
    \draw[rounded corners=3pt, draw=cO, fill=cO!15, line width=0.9pt] (\x-0.31,2.45) rectangle (\x+0.31,3.11);
  \else
    \draw[rounded corners=3pt, draw=black!35, fill=white, line width=0.6pt] (\x-0.31,2.45) rectangle (\x+0.31,3.11);
  \fi
}
\node[core, minimum size=5pt] at (4.1,2.97) {};
\draw[leg] (4.1,2.97) -- (4.1,2.72) node[ml, anchor=north] {1};
\draw[leg] (4.95,2.97) -- (4.95,2.72) node[ml, anchor=north] {2};
\draw[leg] (5.8,2.97) -- (5.8,2.72) node[ml, anchor=north] {3};
\node[font=\sffamily\tiny, text=black!55] at (4.1,2.32) {child};
\node[font=\sffamily\tiny, text=black!55] at (4.95,2.32) {mode};
\node[font=\sffamily\tiny, text=black!55] at (5.8,2.32) {mode};
\draw[black!45, line width=0.4pt] (3.8,1.25) -- (6.1,1.25);
\fill[cO] (3.95,1.25) rectangle ++(0.3,0.86);
\fill[cO] (4.8,1.25) rectangle ++(0.3,0.76);
\fill[black!25] (5.65,1.25) rectangle ++(0.3,0.14);
\node[ml, anchor=north] at (4.1,1.21) {$0.9$};
\node[ml, anchor=north] at (4.95,1.21) {$0.8$};
\node[ml, anchor=north] at (5.8,1.21) {$0.15$};
\node[font=\scriptsize, text=black!60] at (3.62,1.72) {$q_x$};
\node[font=\scriptsize, text=cO] at (4.95,0.62) {$A=\{1\}\cup\{2\}=\{1,2\}$};
\node[inp] at (4.95,0.25) {input: $(h_x,h_v)$};

\node[num, fill=cG] at (7.2,3.88) {3};
\node[ttl] at (7.48,3.88) {Add a correction};
\node[font=\scriptsize, text=cO] at (8.4,3.42) {$A=\{1,2\}$};
\foreach \k/\h in {0/0.62,1/0.42,2/0.27,3/0.16,4/0.09}
  \fill[cG] (7.42+\k*0.13,2.25) rectangle ++(0.09,\h);
\draw[black!45, line width=0.4pt] (7.38,2.25) -- (8.1,2.25);
\node[ml] at (7.74,2.05) {$\eta_A$};
\node[font=\sffamily\tiny, text=black!55] at (7.74,1.86) {sketch};
\foreach \i/\j/\v in {0/0/70,1/0/25,2/0/10,0/1/25,1/1/60,2/1/20,0/2/10,1/2/20,2/2/45}
  \fill[cG!\v] (8.78+\i*0.19,2.83-\j*0.19) rectangle ++(0.17,-0.17);
\draw[black!40, line width=0.3pt] (8.77,2.84) rectangle (9.36,2.25);
\node[ml] at (9.07,2.05) {$\alpha_A$};
\node[font=\sffamily\tiny, text=black!55] at (9.07,1.86) {alignment};
\draw[arr] (7.74,1.72) -- (8.25,1.28);
\draw[arr] (9.07,1.72) -- (8.56,1.28);
\node[draw=cG, fill=cG!12, rounded corners=3pt, line width=0.8pt, font=\small,
      inner sep=3pt] at (8.4,1.05) {$b_\theta(A,s)$};
\node[inp] at (8.4,0.25) {input: $\eta_A,\ \alpha_A,\ \bar h_A,\ h_v$};

\node[ttl, text=black!60] at (10.45,3.88) {Resulting tree};
\coordinate (R2) at (11.2,3.1); \coordinate (B2) at (11.55,2.4);
\coordinate (N2) at (11.9,1.7); \coordinate (C2) at (12.25,1.0);
\draw[bond] (R2) -- (B2); \draw[bond] (N2) -- (C2);
\draw[draw=cO, line width=1.6pt] (B2) -- (N2);
\foreach \a/\k in {-178/4,-148/5,-118/6} \draw[leg] (R2) -- ++(\a:0.55) node[ml, anchor=\a+180] {\k};
\draw[leg] (B2) -- ++(-135:0.45) node[ml, anchor=45] {3};
\draw[leg] (N2) -- ++(-135:0.45) node[ml, anchor=45] {2};
\draw[leg] (C2) -- ++(-135:0.45) node[ml, anchor=45] {1};
\node[core] at (R2) {}; \node[core] at (B2) {}; \node[core] at (C2) {};
\node[core, fill=cO] at (N2) {};
\node[font=\scriptsize, text=cO, anchor=west] at ($(B2)!0.5!(N2)+(0.12,0)$) {$\{1,2\}$};

\node[font=\small] at (6.45,-0.5) {$\ell_\theta(A\mid s)=
  \textcolor{cB}{\log \nu_\theta(v\mid s)}
  +\textcolor{cO}{\sum_{x}\log\bigl(q_x^{\,m_{A,x}}(1-q_x)^{1-m_{A,x}}\bigr)}
  +\textcolor{cG}{b_\theta(A,s)}$};
\end{tikzpicture}
\caption{The three stages of the cut policy, for $d=6$ and
$\mathcal{F}_s=\{\{1\},\{1,2,3\}\}$. (1)~The Vertex Head chooses the vertex
$v$ to split, here $v=\{1,2,3\}$.
(2)~The Split Head gives each child and each mode of $v$ a probability of
moving to the new cut; $A=\{1,2\}$ takes the child $\{1\}$ and the
mode~$2$. (3)~The Correction Head uses tensor features of $A$. The three colored
terms add up to the logit of $A$, which is then normalized over the
candidate cuts.}
\label{fig:policy}
\end{figure}